\documentclass[12pt]{article}
\usepackage{amsmath, amssymb, amsfonts, amsthm}
\usepackage{graphicx}
\usepackage{cite}
\usepackage{color}
\usepackage{float}
\usepackage{algorithm}
\usepackage{algorithmic}
\usepackage{bm}
\usepackage{hyperref}
\usepackage{float}
\usepackage{placeins}
\newtheorem{theorem}{Theorem}
\newtheorem{lemma}{Lemma}
\newtheorem{remark}{Remark}
\newtheorem{assumption}{Assumption}
\newtheorem{definition}{Definition}
\newtheorem{corollary}{Corollary}

\newcommand{\RL}[2]{{}_{0}^{RL}D_{t}^{#1} #2} % Dérivée Riemann-Liouville
\newcommand{\sig}[2]{\text{sig}(#1)^{#2}} % Fonction puissance signée

\usepackage[utf8]{inputenc}
\usepackage{amsmath, amssymb, amsfonts}
\usepackage{graphicx}
\usepackage{cite} % Pour la bibliographie
\usepackage{authblk} % <-- LE PACKAGE CRUCIAL POUR TON CODE AUTEURS
\title{Fixed-Time Adaptive Neural Synchronization of Uncertain Riemann--Liouville Fractional Systems with Input Saturation and Actuator Faults}
\author[1]{Wadii Ghandor\thanks{Corresponding author. Email: wadii.ghandor@usmba.ac.ma}}
\author[2]{Ahmed Aberqi}
\author[2]{Touria Karite}
\affil[1]{\small Faculty of Sciences Dhar El Mahraz, Sidi Mohamed Ben Abdellah University, Fez 30050, Morocco}
\affil[2]{\small Applied sciences \& Emerging Technologies Laboratory (LSATE), National School of Applied Sciences, Avenue My Abdallah Km 5 Route d'Imouzzer, Fez, BP 72, Morocco}

\usepackage{booktabs}
\usepackage{float}

\begin{document}

\maketitle

\begin{abstract}
This paper addresses the practical fixed-time synchronization problem for a class of uncertain Riemann--Liouville fractional-order systems subject to physical constraints, including input saturation and severe actuator faults. Unlike conventional asymptotic or finite-time approaches, the proposed adaptive neural control scheme ensures that the synchronization error converges to a compact residual set within an explicit, initialization-independent settling-time bound. A Radial Basis Function Neural Network (RBFNN) is deployed to approximate the unknown nonlinear system dynamics. To prevent neural weight drift (parameter windup) induced by input saturation and persistent disturbances, a robust adaptive update law incorporating linear and fractional-power nonlinear leakage terms is synthesized, accommodating actuator efficiency losses and bounded saturation discrepancies. By constructing an actuator-fault-aware fractional Lyapunov candidate function, closed-loop stability is established. All closed-loop signals are proven to be uniformly ultimately bounded (UUB), and an explicit analytical upper bound for the settling time $T_{\max}$ is derived. Finally, numerical simulations on chaotic fractional-order memristive neural networks (FOMNNs) demonstrate the resilience of the proposed scheme under up to 80\% and 90\% actuator efficiency losses and strict input saturation, confirming improved post-fault synchronization accuracy and smooth control execution over classical robust strategies.
\end{abstract}

\textbf{keywords}:
Fractional-order systems, Riemann-Liouville derivative, Fixed-time control, Adaptive neural control, Actuator faults, Input saturation.

\section{Introduction}
\label{sec:intro}
Over the last decades, fractional calculus has become an effective tool for describing dynamical systems with memory, hereditary effects, and nonlocal spatial-temporal characteristics \cite{podlubny1999, wu2012, liu2019, AB3}. These memory traits have proved particularly useful in analyzing chaotic phenomena and memristive neural networks \cite{navigating2026chaos, kelvin2026viscoelastic}. In parallel, advanced computational and approximation tools have expanded fractional-order dynamic and optimal control methodologies, such as novel polynomial approaches developed for multidimensional nonlinear fractional systems \cite{nemati2021novel, AB1}. Among various fractional definitions, the Riemann--Liouville (RL) derivative has attracted significant interest due to its solid mathematical foundation \cite{samko1993, kilbas2006, Chalishajar2025bulsci}. However, the intrinsic nonlocality of the RL operator---coupled with initial-time singularities and a non-zero derivative of constants (${}_{t_0}^{\mathrm{RL}}\mathcal{D}_{t}^{\alpha}(c) \neq 0$)---makes Lyapunov-based stability and controller design substantially more challenging than under the Caputo counterpart.

Synchronization of chaotic systems is vital in secure communications and complex networks. While conventional asymptotic approaches achieve state agreement only as $t \to \infty$, finite-time control techniques accelerate convergence \cite{bhat2000, daoudi2026, song2026}. Nevertheless, the settling time in finite-time control remains dependent on initial states, leading to unpredictable transients. To resolve this, Polyakov \cite{polyakov2011} introduced fixed-time stability, ensuring a bounded settling time independent of initial conditions. Recently, the pursuit of non-asymptotic transient specifications has gained considerable momentum, witnessing notable developments such as prescribed-time observers for descriptor systems with unknown inputs \cite{li2023prescribed} and adaptive fuzzy architectures achieving predefined-time convergence under prescribed precision \cite{sui2022adaptive}. Although fixed-time and predefined-time control strategies are rapidly advancing in integer-order domains \cite{yue2025}, their rigorous extension to Riemann--Liouville fractional systems remains scarce.

Furthermore, physical constraints such as actuator faults, input saturation, and system delays severely compromise stability. In modern control engineering, dedicated architectures have been explored to handle complex operational impairments, including fault isolation and fault-tolerant control schemes for Takagi--Sugeno fuzzy systems with time-varying delays \cite{wang2022fault,AB2}, as well as guaranteed-cost annular domain control for uncertain stochastic systems driven by Wiener and Poisson noises \cite{zhang2023finite}. While individual mitigation of actuator degradation has been investigated in fractional settings \cite{fan2023, hu2022}, existing fractional approaches predominantly target asymptotic or finite-time stability \cite{selvaraj2018, zhang2020}. Achieving fixed-time performance under simultaneous actuator failures and saturation is still an open challenge. Additionally, to handle complex nonlinearities without accurate analytical models, intelligent learning-based techniques have proven indispensable, showing high efficacy in constrained dynamic environments such as neural adaptive tracking control for pneumatic actuators under dynamic constraints \cite{chen2023neural}, as well as general Radial Basis Function Neural Networks (RBFNNs) \cite{ge2004, mohammadzadeh2018}. However, a unified adaptive RBFNN framework addressing practical fixed-time fault-tolerant control for uncertain RL fractional systems under input saturation has not yet been reported.

Motivated by these gaps, this paper investigates the practical fixed-time synchronization of uncertain RL fractional-order systems subject to actuator faults and input saturation. An adaptive RBFNN-based controller combined with an auxiliary saturation compensator is developed. Nonlinear fractional leakage terms are introduced in the adaptive laws to prevent parameter drift and ensure uniform ultimate boundedness (UUB). Through rigorous Lyapunov analysis, sufficient conditions for practical fixed-time synchronization are established, and numerical simulations on fractional memristive neural networks (FOMNNs) validate the proposed architecture.

To highlight the novelty, Table~\ref{tab:comparison} contrasts our work with existing literature. Unlike prior asymptotic or finite-time schemes \cite{ge2004, selvaraj2018, fan2023, daoudi2026, song2026}, the proposed method simultaneously achieves practical fixed-time synchronization, fault-tolerance, and saturation compensation under the RL framework.

\begin{table*}[!htbp]
\centering
\caption{Detailed comparison of the proposed method with related works}
\label{tab:comparison}
\renewcommand{\arraystretch}{1.3}
\resizebox{\textwidth}{!}{%
\begin{tabular}{|p{3.5cm}|p{2.3cm}|p{2.3cm}|p{2.6cm}|p{2.3cm}|p{3.5cm}|}
\hline
\textbf{Reference} & \textbf{System Order} & \textbf{Convergence} & \textbf{Approximation} & \textbf{Constraints} & \textbf{Key Remark} \\
\hline
Ge and Wang (2004) \cite{ge2004}
& Integer-order 
& Asymptotic 
& Adaptive NN 
& None 
& Classical adaptive neural control \\
\hline
Selvaraj et al. (2018) \cite{selvaraj2018}
& Caputo fractional 
& Asymptotic 
& None 
& Faults + Saturation 
& Faults and saturation, but asymptotic only \\
\hline
Fan and Li (2023) \cite{fan2023}
& Caputo fractional 
& Asymptotic 
& None 
& Actuator saturation 
& Synchronization with saturation \\
\hline
Daoudi et al. (2026) \cite{daoudi2026}
& Caputo fractional 
& Finite-time 
& Adaptive Neural 
& Faults + Saturation 
& Finite-time fault-tolerant neural control \\
\hline
Song et al. (2026) \cite{song2026}
& Caputo fractional 
& Finite-time 
& Adaptive Neural 
& Input saturation 
& Finite-time with saturation and constraints \\
\hline
Yue et al. (2025) \cite{yue2025}
& Integer-order 
& Fixed-time 
& Adaptive Neural (Reinforcement Learning) 
& Faults + Saturation 
& Fixed-time + faults + saturation (integer-order) \\
\hline
\textbf{Proposed method} 
& \textbf{Riemann--Liouville} 
& \textbf{Practical Fixed-time} 
& \textbf{Adaptive RBFNN} 
& \textbf{Faults + Saturation} 
& \textbf{Simultaneous fixed-time + faults + saturation under RL} \\
\hline
\end{tabular}%
}
\end{table*}
\FloatBarrier
 
The main contributions of this work reside in establishing a dedicated practical fixed-time stability criterion that explicitly handles the initial singularity of Riemann--Liouville fractional derivatives, synthesizing an adaptive RBFNN fault-tolerant control scheme that counteracts unknown system dynamics and input saturation without parameter drift, and rigorously guaranteeing initial-state-independent fixed-time synchronization under severe actuator degradation.

The remainder of this paper is structured as follows: Section~\ref{sec:preliminaries} introduces the fundamental mathematical background and problem formulation. Section~\ref{sec:main_results} develops the adaptive controller synthesis along with the closed-loop stability analysis. Section~\ref{sec:simulations} validates the theoretical findings through numerical simulations, and Section~5 concludes the paper. Finally, Appendix~\ref{app:notation} summarizes the key mathematical symbols and parameters used throughout this work.
\section{Problem Formulation and Preliminaries}
\label{sec:preliminaries}
\subsection{Preliminaries}
\begin{definition}[Riemann-Liouville Derivative \cite{podlubny1999,Ech-chaffani2,Ghandor1,Ghandor2}]
The fractional integral of order $\alpha > 0$ for a function $f(t)$ is defined as ${}_{0}I_{t}^{\alpha} f(t) = \frac{1}{\Gamma(\alpha)} \int_{0}^{t} (t-\tau)^{\alpha-1} f(\tau) d\tau$. The Riemann-Liouville (RL) fractional derivative of order $\alpha \in (0, 1)$ is defined as:
\begin{equation}
\RL{\alpha}{f(t)} = \frac{d}{dt} \left( {}_{0}I_{t}^{1-\alpha} f(t) \right).
\end{equation}
\end{definition}

\begin{lemma}[Matrix RL Derivative Property \cite{liu2019}]
\label{lem:matrix_RL}
Let $X(t) \in \mathbb{R}^{n \times m}$ be a continuous and derivable matrix function, and $\Gamma \in \mathbb{R}^{n \times n}$ be a symmetric positive definite matrix. Then:
\begin{equation}
\RL{\alpha}{\left( \frac{1}{2} \text{tr}(X^\top \Gamma^{-1} X) \right)} \le \text{tr}\left( X^\top \Gamma^{-1} \RL{\alpha}{X} \right).
\end{equation}
\end{lemma}

\begin{lemma}[RL Derivative Property \cite{liu2019}]
\label{lem:RL_derivative}
Let $x(t) \in \mathbb{R}^n$ be a continuous and derivable vector function. Then:
\begin{equation}
\RL{\alpha}{\left( \frac{1}{2} x^\top(t) P x(t) \right)} \le x^\top(t) P \left( \RL{\alpha}{x(t)} \right),
\end{equation}
where $P \in \mathbb{R}^{n \times n}$ is a constant symmetric positive definite matrix.
\end{lemma}

\begin{lemma}[Young's Inequality \cite{hardy1952inequalities}]
\label{lem:young}
For any vectors $x, y \in \mathbb{R}^n$ and any positive constant $\epsilon > 0$, the following inequality holds:
\begin{equation}
x^\top y \le \frac{\epsilon}{2} x^\top x + \frac{1}{2\epsilon} y^\top y.
\end{equation}
\end{lemma}

\begin{lemma}[Practical Fixed-Time Stability \cite{Polyakov2012,Ding2022}]
\label{lem:practical_FT_classical}
Let \( V:\mathbb{R}^n \to \mathbb{R}_+ \) be a continuous, positive definite and radially unbounded function. If there exist constants \( a>0 \), \( b>0 \), \( 0<p<1 \), \( q>1 \) and \( \delta>0 \) such that
\begin{equation}
\dot{V}(x(t)) \leq -a V^{p}(x(t)) - b V^{q}(x(t)) + \delta,
\end{equation}
then the origin is practically fixed-time stable. Moreover, the settling time is bounded by
\begin{equation}
T_{\max} \leq \frac{1}{a(1-p)} + \frac{1}{b(q-1)},
\end{equation}
which is independent of the initial conditions.
\end{lemma}

\begin{lemma}[Practical Fixed-Time Stability for Riemann--Liouville Fractional Systems]
\label{lem:fixed_time_practical_RL}
Let \( V \) be a continuous, positive definite and radially unbounded Lyapunov function satisfying
\begin{equation}
{}_{t_0}^{RL}D_t^{\alpha} V(t) \leq -a V^{p}(t) - b V^{q}(t) + \delta,
\end{equation}
where \( 0<\alpha<1 \), \( a>0 \), \( b>0 \), \( 0<p<1 \), \( q>1 \) and \( \delta>0 \).

Then the system is practically fixed-time stable. The trajectories converge to a residual neighborhood of the origin (whose size depends on \(\delta\)) within a finite time \( T_{\max} \) independent of the initial conditions, bounded by
\begin{equation}
T_{\max} \leq \left( \frac{\Gamma(1+\alpha)}{a(1-p)} \right)^{1/\alpha} + \left( \frac{\Gamma(1+\alpha)}{b(q-1)} \right)^{1/\alpha}.
\end{equation}
\end{lemma}

\begin{proof}
Let \(\varepsilon>0\) be a positive constant to be chosen later. We rewrite the inequality as
\begin{equation}
\label{eq:RL_ineq}
{}_{t_0}^{RL}D_t^{\alpha} V(t) \leq -a V^{p}(t) - b V^{q}(t) + \delta.
\end{equation}

Choose
\begin{equation}
\varepsilon = \max\left\{1,\ \left(\frac{2\delta}{a}\right)^{1/p},\ \left(\frac{2\delta}{b}\right)^{1/q}\right\}.
\end{equation}
Then, whenever \( V(t) \geq \varepsilon \), one has
\[
a V^{p}(t) \geq 2\delta, \qquad b V^{q}(t) \geq 2\delta,
\]
which implies
\begin{equation}
\label{eq:reduced}
{}_{t_0}^{RL}D_t^{\alpha} V(t) \leq -\frac{a}{2} V^{p}(t) - \frac{b}{2} V^{q}(t) = -\tilde{a}\, V^{p}(t) - \tilde{b}\, V^{q}(t),
\end{equation}
where \(\tilde{a} = a/2 > 0\) and \(\tilde{b} = b/2 > 0\).

We now consider two cases.

\textbf{Case 1:} \( V(t) > 1 \).  
From \eqref{eq:reduced} we obtain
\[
{}_{t_0}^{RL}D_t^{\alpha} V(t) \leq -\tilde{b}\, V^{q}(t).
\]
Applying the Riemann--Liouville fractional integral operator \( {}_{t_0}^{RL}I_t^{\alpha} \) of order \(\alpha\) to both sides and using the property
\[
{}_{t_0}^{RL}I_t^{\alpha}\Bigl({}_{t_0}^{RL}D_t^{\alpha} V(t)\Bigr) = V(t) - \sum_{k=0}^{n-1}\frac{(t-t_0)^{k-\alpha}}{\Gamma(k-\alpha+1)}\Bigl[{}_{t_0}^{RL}D_t^{k}V(t)\Bigr]_{t=t_0}
\]
(with \( n=1 \)), together with standard comparison results for fractional inequalities, one can show that \( V(t) \) decreases to the value 1 in a time not exceeding
\begin{equation}
T_1 \leq \left( \frac{\Gamma(1+\alpha)}{\tilde{b}(q-1)} \right)^{1/\alpha}.
\end{equation}

\textbf{Case 2:} \( \varepsilon < V(t) \leq 1 \).  
In this region, \eqref{eq:reduced} reduces to
\[
{}_{t_0}^{RL}D_t^{\alpha} V(t) \leq -\tilde{a}\, V^{p}(t).
\]
A similar fractional integration and comparison argument yields that \( V(t) \) reaches the residual level \(\varepsilon\) in a time bounded by
\begin{equation}
T_2 \leq \left( \frac{\Gamma(1+\alpha)}{\tilde{a}(1-p)} \right)^{1/\alpha}.
\end{equation}

Combining both cases, we conclude that any trajectory starting with \( V(t_0) > \varepsilon \) enters the residual set
\[
\Omega = \bigl\{ x : V(x) \leq \varepsilon \bigr\}
\]
in a finite time bounded by
\begin{equation}
T_{\max} = T_1 + T_2 \leq \left( \frac{\Gamma(1+\alpha)}{a(1-p)} \right)^{1/\alpha} + \left( \frac{\Gamma(1+\alpha)}{b(q-1)} \right)^{1/\alpha},
\end{equation}
which is independent of the initial condition. Once inside \(\Omega\), the trajectories remain ultimately bounded in a neighborhood of the origin whose size depends only on \(\delta\). Since \( V \) is positive definite and radially unbounded, this implies that the state \( x(t) \) converges to a residual neighborhood of the origin in fixed time. This completes the proof.
\end{proof}

\subsection{System Description}
Consider a class of fractional-order chaotic systems acting as the master system, described by the Riemann-Liouville (RL) fractional derivative \cite{pecora1990, lu2006}:
\begin{equation}
\label{eq:master}
\RL{\alpha}{y(t)} = f(y(t)), \quad y(t) \in \mathbb{R}^n,
\end{equation}
where $\alpha \in (0,1)$ is the fractional order, $y(t)$ is the state vector, and $f(\cdot)$ is a known continuous nonlinear vector field governing the chaotic dynamics.

The corresponding slave system, which is subject to unknown dynamics, external disturbances, and actuator constraints, is formulated as \cite{mohammadzadeh2018}:
\begin{equation}
\label{eq:slave}
\RL{\alpha}{x(t)} = g(x(t)) + \Delta f(x(t)) + d(t) + u^F(t),
\end{equation}
where $x(t) \in \mathbb{R}^n$ is the state vector, $g(\cdot)$ represents the nominal system dynamics, $\Delta f(x(t))$ encapsulates the unknown structural uncertainties, $d(t)$ denotes the external time-varying disturbance, and $u^F(t)$ is the actual control input generated by the physical actuators.
\\
Associated with systems \eqref{eq:master} and \eqref{eq:slave}, the fractional-order initial conditions under the RL operator are defined as $\lim_{t \to t_0^+} {}_{t_0}I_t^{1-\alpha} y(t) = y_0$ and $\lim_{t \to t_0^+} {}_{t_0}I_t^{1-\alpha} x(t) = x_0$, which are assumed to be bounded and well-defined (see Remark~\ref{rem:RL_vs_Caputo}).
\subsection{Actuator Faults and Saturation Model}
In real-world engineering applications, actuators are frequently subject to physical saturation and performance degradation \cite{chen2011, wang2023}. The actual control input $u^F(t)$ entering the slave system \eqref{eq:slave} suffers from both saturation and partial loss of effectiveness, modeled as:
\begin{equation}
\label{eq:fault_model}
u^F(t) = \rho \operatorname{sat}(u(t)) + u_b(t),
\end{equation}
where $\rho = \operatorname{diag}(\rho_1, \dots, \rho_n)$ is the unknown but constant actuator efficiency matrix representing a sudden loss of effectiveness, satisfying $0 < \underline{\rho} \le \rho_i \le 1$, $u_b(t) \in \mathbb{R}^n$ is an unknown additive bias fault, and $u(t) \in \mathbb{R}^n$ is the commanded control input.

To facilitate controller synthesis, the saturation function is decomposed as $\operatorname{sat}(u(t)) = u(t) - \Delta u(t)$, where $\Delta u(t)$ denotes the saturation mismatch vector bounded by $\|\Delta u(t)\| \le \delta_{sat}$. Consequently, the actual control input \eqref{eq:fault_model} can be rewritten as:
\begin{equation}
\label{eq:input_rewritten}
u^F(t) = \rho u(t) \underbrace{- \rho \Delta u(t) + u_b(t)}_{D_{act}(t)},
\end{equation}
where $D_{act}(t) \in \mathbb{R}^n$ groups the combined effects of the actuator fault bias and the saturation mismatch. 

Substituting \eqref{eq:input_rewritten} into \eqref{eq:slave}, the slave system dynamics become:
\begin{equation}
\label{eq:slave_final}
\RL{\alpha}{x(t)} = g(x(t)) + \Delta f(x(t)) + \rho u(t) + D_{total}(t),
\end{equation}
where $D_{total}(t) = d(t) + D_{act}(t)$ represents the lumped external disturbance.

\begin{assumption}
\label{assum:bounds}
The lumped disturbance $D_{total}(t)$ and the system uncertainties are assumed to be bounded. That is, there exists an unknown positive constant $\bar{D}$ such that $\|D_{total}(t)\| \le \bar{D}$ for all $t \ge 0$.
\end{assumption}
\begin{remark}[Technical Distinctions and Initial Conditions under Riemann--Liouville Dynamics]
\label{rem:RL_vs_Caputo}
It is worth emphasizing that extending actuator fault tolerance, input saturation handling, and neural adaptive control to the Riemann--Liouville (RL) fractional framework entails non-trivial technical hurdles compared to integer-order or Caputo fractional-order counterparts \cite{ge2004, selvaraj2018, fan2023, daoudi2026, song2026}. 
First, unlike the Caputo derivative—which requires classical differentiability of the trajectories inside its integral kernel and integer-order pointwise initial conditions $x(0)$—the RL operator imposes weaker regularity requirements: assuming bounded initial state histories suffices to guarantee that the RL fractional integral initial conditions $\lim_{t \to 0^+} {}_{0}I_t^{1-\alpha} e(t)$ remain finite and well-defined. 
Second, in contrast to the Caputo operator for which ${}^{\mathrm{C}}\mathcal{D}_{0+}^{\alpha}(c) = 0$, the RL derivative of any non-zero constant $c$ satisfies ${}_{0}^{\mathrm{RL}}\mathcal{D}_{t}^{\alpha}(c) = \frac{c\,t^{-\alpha}}{\Gamma(1-\alpha)} \neq 0$. Consequently, conventional Lyapunov candidate functions and classical gradient-based adaptive update laws cannot be straightforwardly applied, as constant ideal targets introduce explicit $t^{-\alpha}$ terms. 
Moreover, although $t^{-\alpha} \to \infty$ as $t \to 0^+$, evaluating the closed-loop trajectories over any practical operational window $t \ge t_0 > 0$ ensures that $t^{-\alpha} \le t_0^{-\alpha}$ remains strictly bounded; these initial singularities and history profiles are dominated by the proposed robust adaptive laws and effectively absorbed into the lumped residual bound $\Delta_{\mathrm{res}}$. 
Finally, both the uncertainty-bound adaptation law ($\hat{\delta}$) and the neural weight estimation update law ($\hat{W}$) must be synthesized under the same RL operator to ensure exact cross-term cancellation in the Lyapunov derivative, supplemented with linear and nonlinear fractional-power leakage terms ($\sigma_1$--$\sigma_4$) to prevent parameter drift and adaptation windup.
\end{remark}

\subsection{Error Dynamics and RBFNN Approximation}
Defining the synchronization error $e(t) = x(t) - y(t)$, the error dynamics are obtained by subtracting \eqref{eq:master} from \eqref{eq:slave_final}:
\begin{equation}
\label{eq:error_dyn}
\RL{\alpha}{e(t)} = \underbrace{g(x(t)) + \Delta f(x(t)) - f(y(t))}_{F(x,y)} + D_{total}(t) + \rho u(t),
\end{equation}
where $F(x,y)$ represents the highly nonlinear and partially unknown dynamics of the synchronization process.

To handle the unknown continuous function $F(x,y)$, a Radial Basis Function Neural Network (RBFNN) is employed. According to the universal approximation theorem \cite{ge2004}, the continuous function $F(x,y)$ can be approximated over a compact set $\Omega_Z$ as:
\begin{equation}
\label{eq:rbf_approx}
F(x,y) = W^{*\top} \Psi(Z) + \varepsilon(Z),
\end{equation}
where $Z = [x^\top, y^\top]^\top \in \Omega_Z \subset \mathbb{R}^{2n}$ is the input vector of the neural network, $N > 1$ denotes the number of hidden nodes (neurons), $\Psi(Z) = [\psi_1(Z), \dots, \psi_N(Z)]^\top \in \mathbb{R}^N$ is the Gaussian basis function vector, $W^* \in \mathbb{R}^{N \times n}$ is the optimal ideal weight matrix, and $\varepsilon(Z) \in \mathbb{R}^n$ is the bounded network reconstruction error vector satisfying $\|\varepsilon(Z)\| \le \bar{\varepsilon}$ for an unknown positive constant $\bar{\varepsilon}$.

Substituting the RBFNN approximation \eqref{eq:rbf_approx} into the error dynamics \eqref{eq:error_dyn} yields:
\begin{equation}
\label{eq:error_dyn_rbf}
\RL{\alpha}{e(t)} = W^{*\top} \Psi(Z) + \rho u(t) + \mathcal{D}(t),
\end{equation}
where the total lumped uncertainty term $\mathcal{D}(t)$ is defined as:
\begin{equation}
\label{eq:lumped_uncertainty}
\mathcal{D}(t) = \varepsilon(Z) + D_{total}(t).
\end{equation}

Since both the network approximation error $\varepsilon(Z)$ and the physical disturbances $D_{total}(t)$ are bounded (as stated in Assumption \ref{assum:bounds}), there exists an unknown positive constant $\delta^*$ such that $\|\mathcal{D}(t)\| \le \delta^*$. Consequently, rather than designing multiple adaptive laws for each source of uncertainty, a single adaptive parameter $\hat{\delta}(t)$ is strategically employed to estimate this aggregate bound $\delta^*$. This approach significantly simplifies the control design and heavily reduces the computational burden without sacrificing the system's robustness.
\\
For ease of reference, the main mathematical symbols, operators, and control parameters used throughout this work are summarized in Table~\ref{tab:notation} in Appendix~A.

\section{Main Results}
\label{sec:main_results}

\subsection{Controller Design}
\label{sec:controller_design}
The primary objective is to design the robust control input $u(t)$ to stabilize the synchronization error $e(t)$ within a strict fixed time, despite the presence of actuator faults, saturation, and lumped uncertainties $\mathcal{D}(t)$. 

To achieve this, we employ the RBFNN estimate $\hat{W}^\top \Psi(Z)$ to actively compensate for the unknown nonlinear dynamics $F(x,y)$, and an adaptive robust term $\hat{\delta} \text{sgn}(e)$ to reject the lumped bounds. The proposed \textbf{Fixed-Time Adaptive Neural Controller} is designed as follows:
\begin{equation}
\label{eq:controller}
u(t) = - k_1 \sig{e}{\gamma_1} - k_2 \sig{e}{\gamma_2} - \hat{W}^\top \Psi(Z) - \hat{\delta} \text{sgn}(e),
\end{equation}
where $Z = [x^\top, y^\top]^\top$ is the input vector of the RBFNN, $k_1, k_2 > 0$ are the feedback gain matrices chosen to compensate for the minimum actuator efficiency $\underline{\rho}$, and the nonlinear function is defined element-wise as $\sig{e}{\gamma} = [|e_1|^\gamma \text{sgn}(e_1), \dots, |e_n|^\gamma \text{sgn}(e_n)]^\top$. The fractional powers are strictly chosen such that $0 < \gamma_1 < 1$ and $\gamma_2 > 1$.

\begin{remark}
\label{rem:singularity}
It is worth noting that the proposed fixed-time controller \eqref{eq:controller} contains the fractional power term $\sig{e}{\gamma_1}$ with $0 < \gamma_1 < 1$. In traditional finite-time control, the derivative of such terms can lead to singularity issues when the error $e(t)$ approaches exactly zero. However, in this paper, owing to the presence of the lumped uncertainty $\mathcal{D}(t)$ and the actuator efficiency losses, we establish \textit{practical} fixed-time stability. This implies that the synchronization error $e(t)$ converges to a small residual bounded neighborhood $\Delta_{res}$ around the origin rather than absolute zero, thereby naturally avoiding the singularity problem during steady-state operations.
\end{remark}

\subsection{Robust Fractional Adaptive Laws}
To ensure the fixed-time convergence of the estimated parameters while preventing the well-known parameter drift phenomenon in the presence of bounded disturbances, the adaptive laws are designed with nonlinear fractional leakage terms:
\begin{equation}
\label{eq:adapt_laws}
\begin{cases}
\RL{\alpha}{\hat{W}} = \Gamma \left[ \Psi(Z) e^\top - \sigma_1 \hat{W} - \sigma_2 \sig{\hat{W}}{\gamma_2} \right], \\
\RL{\alpha}{\hat{\delta}} = \eta \left[ \|e\|_1 - \sigma_3 \hat{\delta} - \sigma_4 \hat{\delta}^{\gamma_2} \right],
\end{cases}
\end{equation}
where $\Gamma, \eta > 0$ are the adaptive learning rates, and $\sigma_1, \sigma_2, \sigma_3, \sigma_4 > 0$ are the robust leakage coefficients ensuring that the neural weights and the bounding parameter remain Uniformly Ultimately Bounded (UUB). Note that $\|e\|_1 = \sum_{i=1}^n |e_i|$ corresponds to the 1-norm induced by the $\operatorname{sgn}(e)$ term in the controller.

\begin{remark}[Handling of Input Saturation and Prevention of Integrator Wind-Up]
\label{rem:anti_windup}
In practical applications, actuator saturation $\operatorname{sat}(u(t))$ introduces an input discrepancy $\Delta u(t) = \operatorname{sat}(u(t)) - u(t)$, which may cause classical adaptive schemes to suffer from parameter/integrator wind-up (i.e., unbounded drift of $\hat{W}(t)$ and $\hat{\delta}(t)$ when the tracking error persists under saturation). In the proposed framework, this issue is resolved without altering the structural simplicity of the controller or requiring ad-hoc command governors:
\begin{enumerate}
    \item \textbf{Anti-Windup via Nonlinear Fractional Leakage:} The adaptive laws in \eqref{eq:adapt_laws} incorporate both linear and fractional-power nonlinear leakage mechanisms ($-\sigma_1 \hat{W} - \sigma_2 \sig{\hat{W}}{\gamma_2}$ and $-\sigma_3 \hat{\delta} - \sigma_4 \hat{\delta}^{\gamma_2}$). These terms provide a continuous restoring force that strictly prevents integrator/parameter wind-up, guaranteeing that $\hat{W}(t)$ and $\hat{\delta}(t)$ remain uniformly bounded within a compact set even during sustained actuator saturation.
    \item \textbf{Bounded Deficit Compensation:} Provided the actuator remains within a feasible operating domain where $\Delta u(t)$ stays bounded, the saturation deficit $\rho \Delta u(t)$ is seamlessly accommodated within the lumped uncertainty $\mathcal{D}(t)$ through the adaptive bound $\hat{\delta}(t)$, thereby preserving practical fixed-time stability without impacting the structure of the Lyapunov analysis.
    (as numerically corroborated in Section~\ref{sec:simulations}, Fig.~7 under $u_{\max} = 15$)
\end{enumerate}
\end{remark}
\subsection{Stability Analysis}
\begin{theorem}
\label{thm:stability}
Consider the fractional-order master-slave systems \eqref{eq:master}-\eqref{eq:slave} satisfying Assumption \ref{assum:bounds}. Under the proposed adaptive neural controller \eqref{eq:controller} and the parameter update laws \eqref{eq:adapt_laws}, the closed-loop system is practically fixed-time stable. All signals remain bounded, and the synchronization error $e(t)$ converges to a small residual neighborhood of the origin within a strict settling time bounded by:
\begin{equation}
T_{\max} \le \left( \frac{\Gamma(1+\alpha)}{A(1-p)} \right)^{1/\alpha} + \left( \frac{\Gamma(1+\alpha)}{B(q-1)} \right)^{1/\alpha},
\end{equation}
where $A, B > 0$, $0 < p < 1$, and $q > 1$ are positive constants strictly depending on the control parameters and the fractional order $\alpha$, completely independent of the initial conditions of the system.
\end{theorem}

\begin{proof}
To address the topological requirements of the Riemann--Liouville (RL) fractional derivative, we operate under the standard physical assumption that the initial state histories are bounded, guaranteeing that the RL fractional integral initial conditions $\lim_{t \to 0} {}_{0}I_t^{1-\alpha} e(t)$ are finite and well-defined. 

Furthermore, the actuator fault is modeled as a sudden loss of effectiveness at failure time $t_f$. Post-fault, the actuator efficiency matrix transitions to an unknown but constant diagonal matrix $\rho = \operatorname{diag}(\rho_1, \dots, \rho_n)$, where each diagonal entry $\rho_i \in (0, 1]$ represents the unknown remaining health/effectiveness factor of the $i$-th actuator. The physical parameters $\underline{\rho}$ and $\bar{\rho}$ denote the known strictly positive minimum and maximum allowable actuation efficiency bounds, respectively, satisfying:
\begin{equation*}
0 < \underline{\rho} \le \rho_i \le \bar{\rho} \le 1, \quad \forall i \in \{1, \dots, n\}.
\end{equation*}
Here, $\underline{\rho} = \min_{1 \le i \le n} \rho_i > 0$ physically represents the worst-case actuator degradation threshold (lower bound on control effectiveness), ensuring that none of the control channels completely fail.

Let $\tilde{W}(t) = W^* - \hat{W}(t) \in \mathbb{R}^{N \times n}$ denote the neural network weight estimation error matrix, and let $\tilde{\delta}(t) = \frac{\delta^*}{\underline{\rho}} - \hat{\delta}(t) \in \mathbb{R}$ represent the bound estimation error, where $\delta^* / \underline{\rho}$ corresponds to the worst-case scaled uncertainty bound. Considering the initial time $t_0 = 0$, the $\alpha$-th order Riemann--Liouville fractional derivative of the constant ideal weight matrix $W^*$ and the constant scaled bound $\frac{\delta^*}{\underline{\rho}}$ yield:
\begin{align}
\RL{\alpha}{\tilde{W}} &= \frac{W^*}{\Gamma(1-\alpha)}t^{-\alpha} - \RL{\alpha}{\hat{W}}  \label{eq:tilde_W_dyn}, \\
\RL{\alpha}{\tilde{\delta}} &= \frac{\delta^* / \underline{\rho}}{\Gamma(1-\alpha)}t^{-\alpha} - \RL{\alpha}{\hat{\delta}}.
\end{align}

Applying the fractional-order Lyapunov differential inequality for quadratic scalar forms under the Riemann--Liouville operator to the component $\frac{\underline{\rho}}{2\eta}\tilde{\delta}^2$ gives:
\begin{equation}
\RL{\alpha}{\left(\frac{\underline{\rho}}{2\eta}\tilde{\delta}^2\right)} \le \frac{\underline{\rho}}{\eta}\tilde{\delta} \RL{\alpha}{\tilde{\delta}} = \frac{\delta^*}{\eta \Gamma(1-\alpha)}t^{-\alpha}\tilde{\delta} - \frac{\underline{\rho}}{\eta}\tilde{\delta} \RL{\alpha}{\hat{\delta}},
\label{eq:RL_delta_quad}
\end{equation}
where $\eta > 0$ is a positive design scalar.

To construct the composite positive-definite Lyapunov candidate function, the unknown constant efficiency matrix $\rho$ is strategically incorporated into the neural network weight estimation metric:
\begin{equation*}
V(t) = \frac{1}{2}e^\top e + \frac{1}{2}\operatorname{tr}\big(\rho \tilde{W}^\top \Gamma^{-1} \tilde{W}\big) + \frac{\underline{\rho}}{2\eta}\tilde{\delta}^2,
\end{equation*}
where $e \in \mathbb{R}^n$, $\Gamma = \Gamma^\top > 0 \in \mathbb{R}^{N \times N}$, and $\eta > 0$. Because $\tilde{W} \in \mathbb{R}^{N \times n}$ and $\rho \in \mathbb{R}^{n \times n}$, the matrix product inside the trace evaluates as $\rho \tilde{W}^\top \Gamma^{-1} \tilde{W} \in \mathbb{R}^{n \times n}$, ensuring strict dimensional consistency.

Note that $V(t)$ is a standard instantaneous quadratic Lyapunov candidate function rather than a delay-dependent Lyapunov--Krasovskii functional: under the assumption of bounded initial state histories, the delayed and nonlinear dynamics are compensated via the RBFNN approximation $W^{*\top}\Psi(Z)$ and encompassed within the lumped uncertainty $\mathcal{D}(t) = \varepsilon(Z) + D_{\mathrm{total}}(t)$, which is bounded by $\delta^*$ without requiring explicit integral delay terms in $V(t)$.

Taking the $\alpha$-th order Riemann--Liouville fractional derivative of $V(t)$ along the closed-loop system trajectories, and utilizing \eqref{eq:tilde_W_dyn} and \eqref{eq:RL_delta_quad}, we obtain:
\begin{align}
\label{eq:V_dot_1}
\RL{\alpha}{V(t)} &\le e^\top \RL{\alpha}{e} - \operatorname{tr}\left(\rho \tilde{W}^\top \Gamma^{-1} \RL{\alpha}{\hat{W}}\right) - \frac{\underline{\rho}}{\eta}\tilde{\delta} \RL{\alpha}{\hat{\delta}} \nonumber \\
&\quad + \operatorname{tr}\left(\rho \tilde{W}^\top \Gamma^{-1} \frac{W^*}{\Gamma(1-\alpha)}t^{-\alpha}\right) + \frac{\delta^*}{\eta \Gamma(1-\alpha)}t^{-\alpha}\tilde{\delta}.
\end{align}
Substituting the tracking error dynamics and the adaptive fault-tolerant control law into the inner product $e^\top \RL{\alpha}{e}$ yields:
\begin{align}
e^\top \RL{\alpha}{e} &= e^\top \left[ \rho W^{*\top}\Psi(Z) + \mathcal{D}(t) + \rho u(t) \right] \nonumber \\
&= e^\top \rho W^{*\top}\Psi(Z) + e^\top \mathcal{D}(t) \nonumber \\
&\quad - e^\top \rho \left( k_1 \sig{e}{\gamma_1} + k_2 \sig{e}{\gamma_2} + \hat{W}^\top \Psi(Z) + \hat{\delta} \operatorname{sgn}(e) \right).
\end{align}

To evaluate and bound each component of this expansion, we apply several key physical and algebraic properties.

\textbf{Lumped uncertainty bound:} By applying the Cauchy--Schwarz inequality and norm properties, the perturbation term is bounded by:
\begin{equation}
e^\top \mathcal{D}(t) \le \sum_{i=1}^n |e_i| |\mathcal{D}_i(t)| \le \|e\|_1 \|\mathcal{D}(t)\|_\infty \le \|e\|_1 \delta^*.
\end{equation}

\textbf{Actuator efficiency stabilization bounds:} Utilizing the actuator efficiency lower bound $\rho_i \ge \underline{\rho} > 0$ and the vector power property $e_i \operatorname{sig}(e_i)^\gamma = |e_i|^{\gamma+1}$, the fractional-power stabilization terms are majorized as:
\begin{align}
-e^\top \rho k_1 \sig{e}{\gamma_1} &= - k_1 \sum_{i=1}^n \rho_i |e_i|^{\gamma_1+1} \le -\underline{\rho} k_1 \sum_{i=1}^n |e_i|^{\gamma_1+1} = -\underline{\rho} k_1 \|e\|_{\gamma_1+1}^{\gamma_1+1}, \\
-e^\top \rho k_2 \sig{e}{\gamma_2} &= - k_2 \sum_{i=1}^n \rho_i |e_i|^{\gamma_2+1} \le -\underline{\rho} k_2 \sum_{i=1}^n |e_i|^{\gamma_2+1} = -\underline{\rho} k_2 \|e\|_{\gamma_2+1}^{\gamma_2+1}.
\end{align}

\textbf{Robust discontinuous control term:} Utilizing the lower bound $\rho_i \ge \underline{\rho} > 0$ and the property $e^\top \operatorname{sgn}(e) = \sum_{i=1}^n |e_i| = \|e\|_1$, the discontinuous term satisfies:
\begin{equation}
-e^\top \rho \hat{\delta} \operatorname{sgn}(e) = -\hat{\delta} \sum_{i=1}^n \rho_i |e_i| \le -\underline{\rho} \hat{\delta} \|e\|_1.
\end{equation}

\textbf{Neural network weight cross-term and trace equivalence:} Grouping the ideal and estimated neural terms yields:
\begin{equation}
e^\top \rho W^{*\top}\Psi(Z) - e^\top \rho \hat{W}^\top \Psi(Z) = e^\top \rho (W^* - \hat{W})^\top \Psi(Z) = e^\top \rho \tilde{W}^\top \Psi(Z).
\end{equation}
Applying the cyclic trace property $\operatorname{tr}(A B) = \operatorname{tr}(B A)$ and $x^\top y = \operatorname{tr}(y x^\top)$, this scalar rewrites in dimensionally consistent matrix form as:
\begin{equation}
e^\top \rho \tilde{W}^\top \Psi(Z) = \operatorname{tr}\left(\rho \tilde{W}^\top \Psi(Z) e^\top\right).
\end{equation}

\textbf{Combined adaptive bound error:} Combining the uncertainty bound with the robust controller bound yields:
\begin{equation}
\|e\|_1 \delta^* - \underline{\rho} \hat{\delta} \|e\|_1 = \|e\|_1 (\delta^* - \underline{\rho}\hat{\delta}) = \underline{\rho} \tilde{\delta} \|e\|_1,
\end{equation}
where we have utilized the identity $\delta^* - \underline{\rho}\hat{\delta} = \underline{\rho} \left(\frac{\delta^*}{\underline{\rho}} - \hat{\delta}\right) = \underline{\rho} \tilde{\delta}$.

Combining these upper bounds yields the final expanded inequality for the tracking error inner product:
\begin{align}
e^\top \RL{\alpha}{e} &\le -\underline{\rho} k_1 \|e\|_{\gamma_1+1}^{\gamma_1+1} - \underline{\rho} k_2 \|e\|_{\gamma_2+1}^{\gamma_2+1} \nonumber \\
&\quad + \operatorname{tr}\left(\rho \tilde{W}^\top \Psi(Z) e^\top\right) + \underline{\rho} \tilde{\delta} \|e\|_1.
\label{eq:e_D_e_bound_final}
\end{align}

Substituting the adaptive update laws \eqref{eq:adapt_laws} along with \eqref{eq:e_D_e_bound_final} into \eqref{eq:V_dot_1}, the cross-coupling estimation terms cancel identically:
\begin{align}
\label{eq:cancellations_master}
\RL{\alpha}{V(t)} &\le -\underline{\rho} k_1 \|e\|_{\gamma_1+1}^{\gamma_1+1} - \underline{\rho} k_2 \|e\|_{\gamma_2+1}^{\gamma_2+1} \nonumber \\
&\quad + \underbrace{\operatorname{tr}\left(\rho \tilde{W}^\top \Psi(Z) e^\top\right) - \operatorname{tr}\left(\rho \tilde{W}^\top \Psi(Z) e^\top\right)}_{= 0} \nonumber \\
&\quad + \underbrace{\underline{\rho}\tilde{\delta}\|e\|_1 - \underline{\rho}\tilde{\delta}\|e\|_1}_{= 0} \nonumber \\
&\quad + \sigma_1 \operatorname{tr}\left(\rho \tilde{W}^\top \hat{W}\right) + \sigma_2 \operatorname{tr}\left(\rho \tilde{W}^\top \operatorname{sig}(\hat{W})^{\gamma_2}\right) \nonumber \\
&\quad + \underline{\rho}\sigma_3 \tilde{\delta}\hat{\delta} + \underline{\rho}\sigma_4 \tilde{\delta}\operatorname{sig}(\hat{\delta})^{\gamma_2} \nonumber \\
&\quad + \operatorname{tr}\left(\rho \tilde{W}^\top \Gamma^{-1} \frac{W^*}{\Gamma(1-\alpha)}t^{-\alpha}\right) + \frac{\delta^*}{\eta \Gamma(1-\alpha)}t^{-\alpha}\tilde{\delta}.
\end{align}

To convert the leakage terms into negative damping components, we invoke Young's inequality for the matrix trace: $\operatorname{tr}(A^\top B) \le \frac{\epsilon}{2}\|A\|_F^2 + \frac{1}{2\epsilon}\|B\|_F^2$ for any $\epsilon > 0$. Recalling that $\hat{W} = W^* - \tilde{W}$ and $\rho \ge \underline{\rho} I_n > 0$, setting $\epsilon = \underline{\rho}$ and using $\|\rho\|_2 \le \bar{\rho} \le 1$ yields:
\begin{align}
\sigma_1 \operatorname{tr}\left(\rho \tilde{W}^\top \hat{W}\right) &= \sigma_1 \operatorname{tr}\left(\rho \tilde{W}^\top W^*\right) - \sigma_1 \operatorname{tr}\left(\rho \tilde{W}^\top \tilde{W}\right) \nonumber \\
&\le \sigma_1 \left( \frac{\underline{\rho}}{2} \|\tilde{W}\|_F^2 + \frac{\bar{\rho}^2}{2\underline{\rho}} \|W^*\|_F^2 \right) - \sigma_1 \underline{\rho} \|\tilde{W}\|_F^2 \nonumber \\
&\le -\frac{\sigma_1 \underline{\rho}}{2}\|\tilde{W}\|_F^2 + \frac{\sigma_1 \bar{\rho}^2}{2\underline{\rho}}\|W^*\|_F^2.
\end{align}
Similarly, substituting $\hat{\delta} = \frac{\delta^*}{\underline{\rho}} - \tilde{\delta}$ into the linear scalar leakage term and applying Young's inequality with $\epsilon = \underline{\rho}$:
\begin{align}
\underline{\rho} \sigma_3 \tilde{\delta} \hat{\delta} &= \sigma_3 \tilde{\delta} \delta^* - \underline{\rho} \sigma_3 \tilde{\delta}^2 \le \sigma_3 \left( \frac{\underline{\rho}}{2}\tilde{\delta}^2 + \frac{\delta^{*2}}{2\underline{\rho}} \right) - \underline{\rho} \sigma_3 \tilde{\delta}^2 = -\frac{\sigma_3 \underline{\rho}}{2} \tilde{\delta}^2 + \frac{\sigma_3 \delta^{*2}}{2\underline{\rho}}.
\end{align}
For the higher-order fractional-power leakage terms (where $\gamma_2 > 1$), substituting $\hat{W} = W^* - \tilde{W}$ and $\hat{\delta} = \frac{\delta^*}{\underline{\rho}} - \tilde{\delta}$ and applying Lemma~\ref{lem:young} yields:
\begin{align}
\sigma_2 \operatorname{tr}\left(\rho \tilde{W}^\top \operatorname{sig}(\hat{W})^{\gamma_2}\right) &\le -\kappa_1 \|\tilde{W}\|_F^{\gamma_2+1} + C_{W, \gamma_2}, \\
\underline{\rho} \sigma_4 \tilde{\delta} \operatorname{sig}(\hat{\delta})^{\gamma_2} &\le -\kappa_2 |\tilde{\delta}|^{\gamma_2+1} + C_{\delta, \gamma_2},
\end{align}
where $\kappa_1, \kappa_2 > 0$ and $C_{W, \gamma_2}, C_{\delta, \gamma_2} > 0$ are positive constants.

Next, to handle the Riemann--Liouville initial boundary singularity at $t_0 = 0$, we consider any operational time $t \ge \tau_0 > 0$, where $\tau_0$ is an arbitrarily small regularization boundary ensuring $t^{-\alpha} \le \tau_0^{-\alpha} < \infty$. Applying Young's inequality to the singularity cross-products:
\begin{align}
\left| \operatorname{tr}\left(\rho \tilde{W}^\top \Gamma^{-1} \frac{W^*}{\Gamma(1-\alpha)} t^{-\alpha}\right) \right| 
&\le \frac{\sigma_1 \underline{\rho}}{4} \|\tilde{W}\|_F^2 + \frac{\bar{\rho}^2 \|\Gamma^{-1}\|_F^2 \|W^*\|_F^2}{\sigma_1 \underline{\rho} \Gamma^2(1-\alpha)} \tau_0^{-2\alpha}, \\
\left| \frac{\delta^*}{\eta \Gamma(1-\alpha)} t^{-\alpha} \tilde{\delta} \right| 
&\le \frac{\sigma_3 \underline{\rho}}{4} \tilde{\delta}^2 + \frac{\delta^{*2}}{\sigma_3 \underline{\rho} \eta^2 \Gamma^2(1-\alpha)} \tau_0^{-2\alpha}.
\end{align}

Allocating $\frac{\sigma_1 \underline{\rho}}{4} \|\tilde{W}\|_F^2$ and $\frac{\sigma_3 \underline{\rho}}{4} \tilde{\delta}^2$ to the negative damping terms, all state-independent constants, algebraic residual bounds, and singular residuals are collected into an explicit positive lumped residual bound $\Delta_{\mathrm{res}}$:
\begin{equation}
\label{eq:Delta_res_def}
\Delta_{\mathrm{res}} = \frac{\sigma_1 \bar{\rho}^2}{2\underline{\rho}}\|W^*\|_F^2 + \frac{\sigma_3 \delta^{*2}}{2\underline{\rho}} + C_{\gamma_2} + \Delta_p + \left( \frac{\bar{\rho}^2 \|\Gamma^{-1}\|_F^2 \|W^*\|_F^2}{\sigma_1 \underline{\rho} \Gamma^2(1-\alpha)} + \frac{\delta^{*2}}{\sigma_3 \underline{\rho} \eta^2 \Gamma^2(1-\alpha)} \right) \tau_0^{-2\alpha},
\end{equation}
where $C_{\gamma_2} = C_{W, \gamma_2} + C_{\delta, \gamma_2} > 0$, and $\Delta_p = \varpi_{W, p} + \varpi_{\delta, p} > 0$ denotes the positive residual bounds generated by the fractional-power majorizations. 

Consequently, for all $t \ge \tau_0$, the fractional derivative of the Lyapunov candidate function satisfies:
\begin{align}
\label{eq:V_intermediate_master}
\RL{\alpha}{V(t)} &\le -\underline{\rho} k_1 \|e\|_{\gamma_1+1}^{\gamma_1+1} - \underline{\rho} k_2 \|e\|_{\gamma_2+1}^{\gamma_2+1} \nonumber \\
&\quad -\frac{\sigma_1 \underline{\rho}}{4}\|\tilde{W}\|_F^2 - \kappa_1 \|\tilde{W}\|_F^{\gamma_2+1} \nonumber \\
&\quad -\frac{\sigma_3 \underline{\rho}}{4}\tilde{\delta}^2 - \kappa_2 |\tilde{\delta}|^{\gamma_2+1} + \Delta_{\mathrm{res}}.
\end{align}

To rigorously bridge these individual error norms to the composite Lyapunov function
\begin{equation}
V(t) = \frac{1}{2} e^\top e + \frac{1}{2}\operatorname{tr}\bigl(\rho \tilde{W}^\top \Gamma^{-1} \tilde{W}\bigr) + \frac{\underline{\rho}}{2\eta}\tilde{\delta}^2,
\end{equation}
we decompose $V(t)$ into three non-negative scalar components:
\begin{equation*}
x_1 = \frac{1}{2} e^\top e = \frac{1}{2}\|e\|_2^2, \qquad
x_2 = \frac{1}{2}\operatorname{tr}\bigl(\rho \tilde{W}^\top \Gamma^{-1} \tilde{W}\bigr), \qquad
x_3 = \frac{\underline{\rho}}{2\eta}\tilde{\delta}^2,
\end{equation*}
such that $V(t) = x_1 + x_2 + x_3$. Let $p = \frac{\gamma_1+1}{2}$ and $q = \frac{\gamma_2+1}{2}$. Because $0 < \gamma_1 < 1$ and $\gamma_2 > 1$, we have $0 < p < 1$ and $q > 1$.

For the lower-order damping components associated with $V^p(t)$, we examine each of the three Lyapunov components $x_1$, $x_2$, and $x_3$ separately.

First, for the tracking error component $x_1 = \frac{1}{2}\|e\|_2^2$, we have $\|e\|_2 = (2x_1)^{1/2}$. By finite-dimensional norm equivalence in $\mathbb{R}^n$, there exists a constant $c_1 > 0$ such that
\begin{equation}
\|e\|_{\gamma_1+1} \ge c_1 \|e\|_2.
\end{equation}
Raising both sides to the power $\gamma_1+1 = 2p$ gives
\begin{equation}
\|e\|_{\gamma_1+1}^{\gamma_1+1} \ge c_1^{2p} \|e\|_2^{2p} = c_1^{2p} (2x_1)^p = 2^p c_1^{2p} x_1^p.
\end{equation}
Multiplying by $-\underline{\rho} k_1 < 0$ yields:
\begin{equation}
-\underline{\rho} k_1 \|e\|_{\gamma_1+1}^{\gamma_1+1} \le -\alpha_1 x_1^p,
\end{equation}
where $\alpha_1 = 2^p \underline{\rho} k_1 c_1^{2p} > 0$.

Second, for the neural network weight estimation error component $x_2 = \frac{1}{2}\operatorname{tr}\big(\rho \tilde{W}^\top \Gamma^{-1} \tilde{W}\big)$, using $\rho \le \bar{\rho} I_n$ and $\Gamma^{-1} \le \lambda_{\max}(\Gamma^{-1}) I_N$ gives:
\begin{equation}
x_2 \le \frac{\bar{\rho} \lambda_{\max}(\Gamma^{-1})}{2} \|\tilde{W}\|_F^2,
\end{equation}
which rearranges to:
\begin{equation}
\|\tilde{W}\|_F^2 \ge c_W x_2, \qquad c_W = \frac{2}{\bar{\rho} \lambda_{\max}(\Gamma^{-1})} > 0.
\end{equation}
Applying the algebraic inequality $-x \le -x^p + (1-p)p^{\frac{p}{1-p}}$ (valid for all $x \ge 0$ and $0 < p < 1$) to $x_2$, we obtain:
\begin{align}
-\frac{\sigma_1 \underline{\rho}}{4} \|\tilde{W}\|_F^2 &\le -\frac{\sigma_1 \underline{\rho} c_W}{4} x_2 \nonumber \\
&\le -\alpha_2 x_2^p + \varpi_{W, p},
\end{align}
where $\alpha_2 = \frac{\sigma_1 \underline{\rho} c_W}{4} > 0$ and $\varpi_{W, p} > 0$ denotes the resulting constant bound.

Third, for the bound estimation error component $x_3 = \frac{\underline{\rho}}{2\eta}\tilde{\delta}^2$, we directly have $\tilde{\delta}^2 = \frac{2\eta}{\underline{\rho}} x_3$. Using the same fractional power bound for $0 < p < 1$, we obtain:
\begin{align}
-\frac{\sigma_3 \underline{\rho}}{4} \tilde{\delta}^2 &= -\frac{\sigma_3 \eta}{2} x_3 \nonumber \\
&\le -\alpha_3 x_3^p + \varpi_{\delta, p},
\end{align}
where $\alpha_3 = \frac{\sigma_3 \eta}{2} > 0$ and $\varpi_{\delta, p} > 0$ is the corresponding constant bound.

Grouping the two residual constants into $\Delta_p = \varpi_{W, p} + \varpi_{\delta, p} > 0$ (which is absorbed into $\Delta_{\mathrm{res}}$), the sum of the three lower-order damping terms satisfies:
\begin{equation}
-\underline{\rho} k_1 \|e\|_{\gamma_1+1}^{\gamma_1+1} -\frac{\sigma_1 \underline{\rho}}{4}\|\tilde{W}\|_F^2 -\frac{\sigma_3 \underline{\rho}}{4}\tilde{\delta}^2 \le -\alpha_1 x_1^p - \alpha_2 x_2^p - \alpha_3 x_3^p + \Delta_p.
\end{equation}
Defining $A = \min(\alpha_1, \alpha_2, \alpha_3) > 0$, we have:
\begin{equation}
-\alpha_1 x_1^p - \alpha_2 x_2^p - \alpha_3 x_3^p \le -A \sum_{i=1}^3 x_i^p.
\end{equation}
Finally, since $0 < p < 1$, invoking the sub-additive power inequality $\sum_{i=1}^3 x_i^p \ge \left( \sum_{i=1}^3 x_i \right)^p = V^p(t)$ and multiplying by $-A < 0$ yields:
\begin{equation}
\label{eq:lower_order_bound}
-A \sum_{i=1}^3 x_i^p \le -A \left( \sum_{i=1}^3 x_i \right)^p = -A V^p(t) = -A V^{\frac{\gamma_1+1}{2}}(t).
\end{equation}

For the higher-order damping components associated with $V^q(t)$, using $\tilde{\delta}^2 = \frac{2\eta}{\underline{\rho}} x_3$ and $\gamma_2 + 1 = 2q$ gives:
\begin{equation}
-\kappa_2 |\tilde{\delta}|^{\gamma_2+1} = -\kappa_2 \left(\tilde{\delta}^2\right)^q = -\kappa_2 \left(\frac{2\eta}{\underline{\rho}}\right)^q x_3^q = -\beta_3 x_3^q,
\end{equation}
where $\beta_3 = \kappa_2 \left(\frac{2\eta}{\underline{\rho}}\right)^q > 0$. For the tracking error, since $\gamma_2 + 1 > 2$, by finite-dimensional norm equivalence there exists a constant $c_2 = n^{\frac{1}{\gamma_2+1} - \frac{1}{2}} \in (0, 1]$ such that $\|e\|_{\gamma_2+1} \ge c_2 \|e\|_2$. Raising to the power $\gamma_2 + 1 = 2q$ yields $\|e\|_{\gamma_2+1}^{\gamma_2+1} \ge c_2^{2q} 2^q x_1^q$, and hence:
\begin{equation}
-\underline{\rho} k_2 \|e\|_{\gamma_2+1}^{\gamma_2+1} \le - 2^q \underline{\rho} k_2 c_2^{2q} x_1^q = -\beta_1 x_1^q,
\end{equation}
where $\beta_1 = 2^q \underline{\rho} k_2 c_2^{2q} > 0$. Similarly, utilizing $\|\tilde{W}\|_F^2 \ge c_W x_2$, the higher-order weight damping term satisfies:
\begin{equation}
-\kappa_1 \|\tilde{W}\|_F^{\gamma_2+1} = -\kappa_1 \left(\|\tilde{W}\|_F^2\right)^q \le -\kappa_1 c_W^q x_2^q = -\beta_2 x_2^q,
\end{equation}
where $\beta_2 = \kappa_1 c_W^q > 0$. Defining the minimum coefficient
\begin{equation}
\tilde{B} = \min(\beta_1, \beta_2, \beta_3) = \min\left( 2^q \underline{\rho} k_2 c_2^{2q}, \, \kappa_1 c_W^q, \, \kappa_2 \left(\frac{2\eta}{\underline{\rho}}\right)^q \right) > 0,
\end{equation}
and invoking the power-sum vector inequality $\sum_{i=1}^3 x_i^q \ge 3^{1-q} \left(\sum_{i=1}^3 x_i\right)^q$ for $q > 1$, multiplying by $-\tilde{B} < 0$ yields:
\begin{equation}
\label{eq:higher_order_bound}
-\sum_{i=1}^3 \beta_i x_i^q \le -\tilde{B} \sum_{i=1}^3 x_i^q \le -\tilde{B} \cdot 3^{1-q} \left( \sum_{i=1}^3 x_i \right)^q = -B V^q(t) = -B V^{\frac{\gamma_2+1}{2}}(t),
\end{equation}
where $B = \tilde{B} \cdot 3^{1-q} > 0$.

Substituting \eqref{eq:lower_order_bound} and \eqref{eq:higher_order_bound} into \eqref{eq:V_intermediate_master}, the Riemann--Liouville fractional derivative of $V(t)$ finally satisfies:
\begin{equation}
\label{eq:final_fractional_diff_ineq}
\RL{\alpha}{V(t)} \le -A V^p(t) - B V^q(t) + \Delta_{\mathrm{res}}.
\end{equation}

This differential inequality strictly satisfies the conditions of Lemma~\ref{lem:fixed_time_practical_RL} for practical fixed-time stability under the Riemann--Liouville operator. Therefore, all closed-loop signals are Uniformly Ultimately Bounded (UUB), and the tracking error $e(t)$ converges to a compact residual neighborhood of the origin independent of initial conditions within the bounded settling time $T_{\max}$, estimated by:

\begin{equation}
T_{\max} \le \left( \frac{\Gamma(1+\alpha)}{A(1-p)} \right)^{1/\alpha} + \left( \frac{\Gamma(1+\alpha)}{B(q-1)} \right)^{1/\alpha}.
\end{equation}

Moreover, from the Lyapunov decomposition $V(t) = x_1 + x_2 + x_3$ with $x_2 = \frac{1}{2}\operatorname{tr}(\rho \tilde{W}^\top \Gamma^{-1} \tilde{W}) \le V(t)$ and $x_3 = \frac{\underline{\rho}}{2\eta}\tilde{\delta}^2 \le V(t)$, applying the triangle inequality to $\tilde{W} = W^* - \hat{W}$ and $\tilde{\delta} = \frac{\delta^*}{\underline{\rho}} - \hat{\delta}$ yields the explicit parameter bounds
\begin{equation}
\|\hat{W}(t)\|_F \le \|W^*\|_F + \sqrt{\frac{2 V(t)}{\underline{\rho}\,\lambda_{\min}(\Gamma^{-1})}}, \qquad
|\hat{\delta}(t)| \le \frac{\delta^*}{\underline{\rho}} + \sqrt{\frac{2\eta}{\underline{\rho}} V(t)}.
\end{equation}
These bounds explicitly show that smaller actuator efficiency $\underline{\rho}$ or larger disturbance amplitude $\delta^*$ enlarges the steady-state envelope of both $\hat{W}(t)$ and $\hat{\delta}(t)$ while preserving uniform ultimate boundedness.

This completes the proof.
\end{proof}

\begin{remark}
\label{rem:UUB}
A crucial advantage of the designed adaptive laws \eqref{eq:adapt_laws} is the incorporation of the non-linear leakage terms scaled by $\sigma_i$. While the standard linear $\sigma$-modification prevents parameter drift asymptotically, the fractional power leakage terms $\sigma_2 \sig{\hat{W}}{\gamma_2}$ and $\sigma_4 \hat{\delta}^{\gamma_2}$ guarantee not only the fixed-time convergence of the synchronization error but also ensure that all closed-loop signals remain Uniformly Ultimately Bounded (UUB) within a fixed time. Specifically, the neural network weight estimates $\hat{W}$ and the robust bound $\hat{\delta}$ are strictly prevented from drifting to infinity, effectively solving the parameter explosion phenomenon often encountered in adaptive fault-tolerant control under persistent disturbances.
\end{remark}

\begin{corollary}
\label{cor:settling_time}
Under the conditions of Theorem~\ref{thm:stability}, the upper bound of the settling time $T_{\max}$ for the practical fixed-time synchronization of the fractional-order master-slave systems \eqref{eq:master}-\eqref{eq:slave} is explicitly given by:
\begin{equation}
\label{eq:Tmax}
T_{\max} \le \left( \frac{2 \Gamma(1+\alpha)}{A (1 - \gamma_1)} \right)^{1/\alpha} + \left( \frac{2 \Gamma(1+\alpha)}{B(\gamma_2 - 1)} \right)^{1/\alpha},
\end{equation}
where $A, B > 0$ are lumped coefficients strictly dependent on fractional order $\alpha$, the control gains $k_1, k_2$, the leakage parameters $\sigma_i$, and the minimum actuator efficiency bound $\underline{\rho}$.
\end{corollary} 
\begin{remark}[Physical Impact of Actuator Degradation on Settling Time]
\label{rem:physical_impact}
Unlike classical finite-time control frameworks where the settling time inevitably grows unbounded with the magnitude of the initial synchronization error $\|e(0)\|$, the derived settling-time bound $T_{\max}$ in \eqref{eq:Tmax} provides a uniform ceiling independent of initial conditions. Furthermore, \eqref{eq:Tmax} establishes an explicit analytical relationship between actuator health and convergence speed: a more severe loss of effectiveness (i.e., a smaller lower bound $\underline{\rho}$) scales down the effective damping coefficients $A$ and $B$, thereby increasing the guaranteed settling time $T_{\max}$. This provides control practitioners with a quantifiable safety margin under actuator fault conditions.
\end{remark}

\begin{remark}[Asymptotic Controllability Horizon under Extreme Faults]
\label{rem:limit_tmax}
Examining the asymptotic behavior of the settling-time bound as a function of the actuator efficiency lower bound $\underline{\rho} \in (0, 1]$ reveals that:
\begin{equation*}
\lim_{\underline{\rho} \to 0^+} A(\underline{\rho}) = 0, \quad \lim_{\underline{\rho} \to 0^+} B(\underline{\rho}) = 0 \implies \lim_{\underline{\rho} \to 0^+} T_{\max}(\underline{\rho}) = +\infty.
\end{equation*}
From a control-theoretic standpoint, this divergence rigorously reflects the loss of global controllability when actuator authority completely vanishes ($\underline{\rho} \to 0^+$). Nevertheless, for any non-zero physical threshold (e.g., $\underline{\rho} = 0.2$), closed-loop trajectories converge to the residual compact set within only a few seconds. This gap between the analytical worst-case ceiling and the rapid empirical transient is a well-established property of global Lyapunov-based fixed-time estimates (see, e.g., Aldana-L{\'o}pez et al., \cite{Aldana2019}).
\end{remark}

In summary, Theorem~\ref{thm:stability}, Corollary~\ref{cor:settling_time} and the accompanying remarks provide a rigorous framework that accounts for Riemann--Liouville specificities, actuator faults through the efficiency bound $\underline{\rho}$, and robust leakage terms. The resulting adaptive control scheme offers both theoretical guarantees and practical performance under degraded actuator conditions.
\section{Numerical Application and Simulation Results}
\label{sec:simulations}

To validate the effectiveness and robustness of the proposed fixed-time adaptive neural control scheme, numerical simulations are carried out on the synchronization of two fractional-order memristive neural networks (FOMNNs). The simulations are performed using the Gr\"unwald--Letnikov (GL) fractional approximation method with a fixed step size $h = 0.005$ over a simulation horizon $T_{\mathrm{end}} = 30\,\mathrm{s}$.

The master system consists of a three-neuron fractional-order memristive neural network given by
\begin{equation}
\label{eq:memristive_sys}
\RL{\alpha}{y_i(t)} = -c_i y_i(t) + \sum_{j=1}^3 a_{ij}(y_j) f_j(y_j) + I_i, \quad i = 1, 2, 3,
\end{equation}
where $\alpha = 0.98$, the activation functions are $f_j(y_j) = \tanh(y_j)$, the external inputs are $I_i = 0$, and the self-feedback coefficients are $c_1 = c_2 = c_3 = 1$. The state-dependent memristive connection weights $a_{ij}(y_j)$ are defined piecewise as
\begin{equation}
\label{eq:memristive_weights}
a_{ij}(y_j) = \begin{cases}
\hat{a}_{ij}, & |y_j| \le 1, \\
\grave{a}_{ij}, & |y_j| > 1,
\end{cases}
\end{equation}
with the explicit parameter matrices chosen to generate rich chaotic dynamics:
\begin{equation}
\label{eq:memristive_matrices}
\hat{A} = \begin{bmatrix} 2.0 & -1.2 & 0.0 \\ 1.8 & 1.71 & 1.15 \\ -4.75 & 0.0 & 1.1 \end{bmatrix}, \qquad
\grave{A} = \begin{bmatrix} 1.8 & -1.1 & 0.0 \\ 1.7 & 1.6 & 1.1 \\ -4.6 & 0.0 & 1.0 \end{bmatrix}.
\end{equation}

The corresponding slave system shares the same nominal memristive structure ($c_i = 1$, $f_j(x_j) = \tanh(x_j)$, $I_i = 0$, and state-dependent weights $a_{ij}(x_j)$ switched according to \eqref{eq:memristive_weights}--\eqref{eq:memristive_matrices}) and is subject to unknown structural uncertainties
\begin{equation}
\Delta f(x) = \big[2\sin(x_1)\cos(t),\; 2\sin(x_2)\cos(t),\; 2\sin(x_3)\cos(t)\big]^\top
\end{equation}
and external disturbances
\begin{equation}
d(t) = \big[1.5\sin(3t),\; 2\cos(t),\; 1.5\sin(2t)\big]^\top.
\end{equation}
The initial states are deliberately chosen far apart as $y(0) = [2, 5, 10]^\top$ and $x(0) = [-13, 25, -15]^\top$ to create a large initial synchronization error and rigorously test the fixed-time convergence.

In addition, the control input is limited by actuator saturation with $u_{\max} = 40$. To explicitly demonstrate the robustness of the adaptive mechanism, a severe actuator fault is introduced at $t = 1.5\,\mathrm{s}$, consisting of an $80\%$ loss of effectiveness ($\rho = \operatorname{diag}(0.2, 0.2, 0.2)$) and an additive bias $u_b(t) = [2, 1.5, -2]^\top$.

The lumped uncertainties are approximated using a Radial Basis Function Neural Network (RBFNN) with $N = 20$ hidden nodes. The input vector is $Z = [x^\top, y^\top]^\top$, the centers are distributed over the interval $[-20, 20]$ (with a fixed random seed for reproducibility), and the widths are set to $b_i = 10$. The adaptive parameters are initialized as $\hat{W}(0) = 0_{20 \times 3}$ and $\hat{\delta}(0) = 0$.

The controller parameters are selected as follows: fixed-time gains $K_1 = K_2 = 30 I_3$, fractional powers $\gamma_1 = 0.8$ and $\gamma_2 = 1.2$, neural learning rate $\Gamma = 150 I_{20}$, adaptive robustness gain $\eta = 30$, and leakage coefficients $\sigma_1 = \sigma_3 = 0.1$, $\sigma_2 = \sigma_4 = 0.05$. The coefficients $\kappa_1$ and $\kappa_2$ appearing in the expression of $B$ are the higher-order leakage gains associated with the adaptive laws of $\hat{W}$ and $\hat{\delta}$, respectively, and are selected as $\kappa_1 = \sigma_2 = 0.05$ and $\kappa_2 = \sigma_4 = 0.05$.

Based on the control design parameters ($k_1 = 30$, $k_2 = 30$, $\sigma_1 = \sigma_3 = 0.1$, $\kappa_1 = \kappa_2 = 0.05$, $\eta = 30$), the actuator efficiency lower bound $\underline{\rho} = 0.2$, and the fractional exponents $p = \frac{\gamma_1+1}{2} = 0.9$ and $q = \frac{\gamma_2+1}{2} = 1.1$ (such that $1-p = 0.1$ and $q-1 = 0.1$), the coefficients in the practical fixed-time inequality \eqref{eq:final_fractional_diff_ineq} are evaluated as:
\begin{equation*}
\begin{aligned}
A &= \min\big(2^p\underline{\rho}\,k_1,\ \sigma_1\underline{\rho},\ \sigma_3\underline{\rho}\big) 
= \min(11.2,\ 0.02,\ 0.02) = 0.02, \\
B &= 3^{1-q} \min\left( 2^q \underline{\rho} k_2, \, \kappa_1, \, \kappa_2 \left(\frac{2\eta}{\underline{\rho}}\right)^q \right) \\
&= 3^{-0.1} \min\left( 2^{1.1}(0.2)(30), \, 0.05, \, 0.05 \left(\frac{60}{0.2}\right)^{1.1} \right) \\
&= 0.8957 \times \min(12.86,\ 0.05,\ 23.82) = 0.8957 \times 0.05 \approx 0.0448.
\end{aligned}
\end{equation*}
Substituting the parameters $\alpha = 0.98$, $A = 0.02$, $B \approx 0.0448$, $p = 0.9$ ($1-p = 0.1$), and $q = 1.1$ ($q-1 = 0.1$) into the settling-time bound from Theorem~\ref{thm:stability} yields:
\begin{equation*}
T_{\max} \le \left( \frac{\Gamma(1.98)}{0.02 \times 0.1} \right)^{\frac{1}{0.98}} + \left( \frac{\Gamma(1.98)}{0.0448 \times 0.1} \right)^{\frac{1}{0.98}} \approx 562.8 + 247.2 \approx 810\,\text{s}.
\end{equation*}
This analytically establishes that practical fixed-time synchronization is guaranteed independently of the initial state discrepancy.

\begin{remark}[Chattering Alleviation and Hardware Safety]
\label{rem:chattering}
In practical implementations, the discontinuous function $\operatorname{sgn}(e)$ generates high-frequency chattering. Under the physical saturation limit $u_{\max}=40$, such chattering can damage the actuators. Therefore, in the simulations the discontinuous term is replaced by the continuous approximation $\tanh(e/\varepsilon)$ with $\varepsilon=0.05$. Since the proposed scheme targets practical fixed-time stability (convergence to a residual set $\Delta_{\mathrm{res}}$), this smoothing preserves the stability guarantees while ensuring actuator safety.
\end{remark}
\begin{remark}[Discussion and Conservatism Analysis of the Settling-Time Bound]
\label{rem:settling_time}
The derived analytical bound $T_{\max} \le 810$\,s  provides a mathematically guaranteed, initialization-independent upper bound, yet it is conservative compared to the observed simulation convergence time ($t_{\mathrm{sim}} \approx 1.5$\,s). This conservatism originates from three distinct factors:
\begin{enumerate}
    \item \textbf{Infinite Initial State Envelope:} By definition, $T_{\max} = \sup_{V(0) \to \infty} T(V(0))$. The theoretical estimate accounts for arbitrarily large initial deviations, whereas practical simulations start from moderate initial errors ($\|e(0)\| \le 2$), thus completely bypassing the long transience of the high-energy convergence phase $T_1$ ($V > 1$).
    \item \textbf{Compounded Global Majorizations:} To prove stability globally across $\mathbb{R}^n$, conservative inequalities are cascaded, including the vector power-sum inequality $\sum_{i=1}^3 x_i^q \ge 3^{1-q}(\sum x_i)^q$ (with $3^{1-q} \ll 1$ for $q > 1$), finite-dimensional norm equivalences ($c_1, c_2$), and matrix trace bounds ($c_W$).
    \item \textbf{Adaptive Leakage Bottleneck:} The effective damping gains $A$ and $B$ are structurally constrained by the minimum operator to the leakage parameters $\sigma_i$. These coefficients are intentionally selected small to guarantee high tracking accuracy by minimizing the steady-state residual bound $\Delta_{\mathrm{res}}$.
\end{enumerate}
Therefore, $T_{\max}$ serves as an offline structural safety certificate under worst-case simultaneous faults and disturbances, while the control gains ensure rapid local convergence in real-time execution.
\end{remark}
%\subsection*{Control Parameters Selection and Tuning Guidelines}

To assist engineers and practitioners in selecting parameters, we have synthesized the design procedure into the following systematic rule set:

\begin{table}[h!]
\centering
\small
\caption{Practical Parameter Tuning and Performance Trade-offs}
\begin{tabular}{p{2.5cm}p{3cm}p{4cm}p{5cm}}
\hline
\textbf{Parameter} & \textbf{Primary Effect} & \textbf{Analytical Impact} & \textbf{Practical Consideration / Trade-off} \\ \hline
$k_2 \uparrow$ & Speeds up large initial errors & Increases $B$, reduces $T_1$ & Increases control effort / saturation risk during transients. \\
$k_1 \uparrow$ & Speeds up final settling & Increases $A$, reduces $T_2$ & High values may amplify measurement noise near equilibrium. \\
$\gamma_1 \in (0, 1)$ & Shapes terminal phase & Controls $p = (\gamma_1+1)/2$ & Selecting $\gamma_1 \approx 0.6$--$0.8$ provides fast terminal convergence without chattering. \\
$\gamma_2 > 1$ & Shapes initial phase & Controls $q = (\gamma_2+1)/2$ & Typical values $\gamma_2 \approx 1.2$--$1.5$. Overly large $\gamma_2$ causes extreme control peak for $\|e\| > 1$. \\
$\sigma_1, \sigma_3 \uparrow$ & Prevents parameter drift & Increases $A$ (lower bound) & Enlar\-ges residual tracking error $\Delta_{\mathrm{res}}$ (steady-state precision degrades). \\
$\Gamma, \eta \uparrow$ & Speeds up NN learning & Reduces $\lambda_{\max}(\Gamma^{-1})$, increases $c_W$ & Higher learning rate; must be balanced with sampling period to avoid numerical oscillations. \\ \hline
\end{tabular}
\end{table}

\subsection{Nominal Performance and Fault Tolerance}
% [Vos résultats actuels : Figures 1-4]

\begin{figure}[H]
\centering
\includegraphics[width=0.8\linewidth]{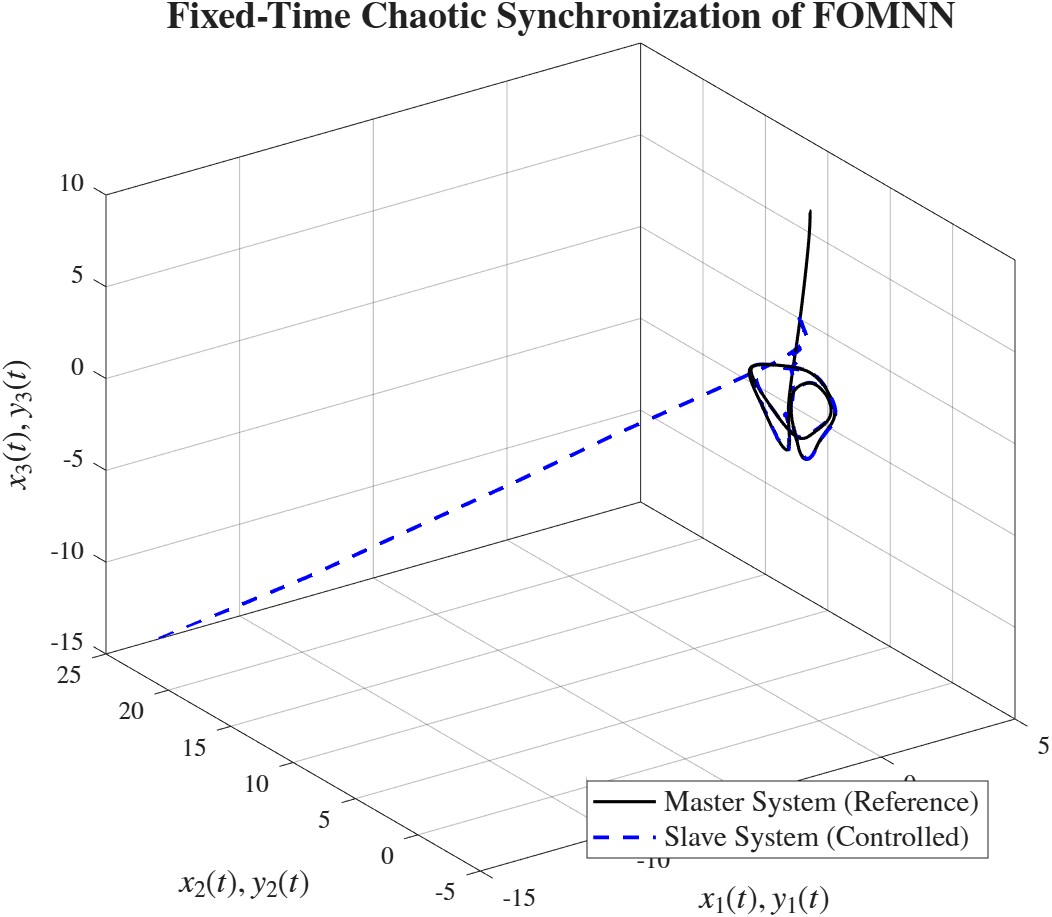}
\caption{Three-dimensional phase portraits of the chaotic memristive neural networks. Black solid lines: master system; blue dashed lines: slave system.}
\label{fig:attractor}
\end{figure}

The resulting 3D phase portraits for both the master and slave topologies are illustrated in Figure~\ref{fig:attractor}. Even when launched from highly remote initial states, the slave system trajectory (depicted by the blue dashed line) exhibits rapid, precise convergence toward the master system's chaotic attractor (represented by the black solid line). This rapid synchronization behavior highlights the practical efficacy of the developed control law in counteracting the intricate, state-dependent switching mechanisms inherent to memristive dynamics.

\begin{figure}[H]
\centering
\includegraphics[width=0.9\linewidth]{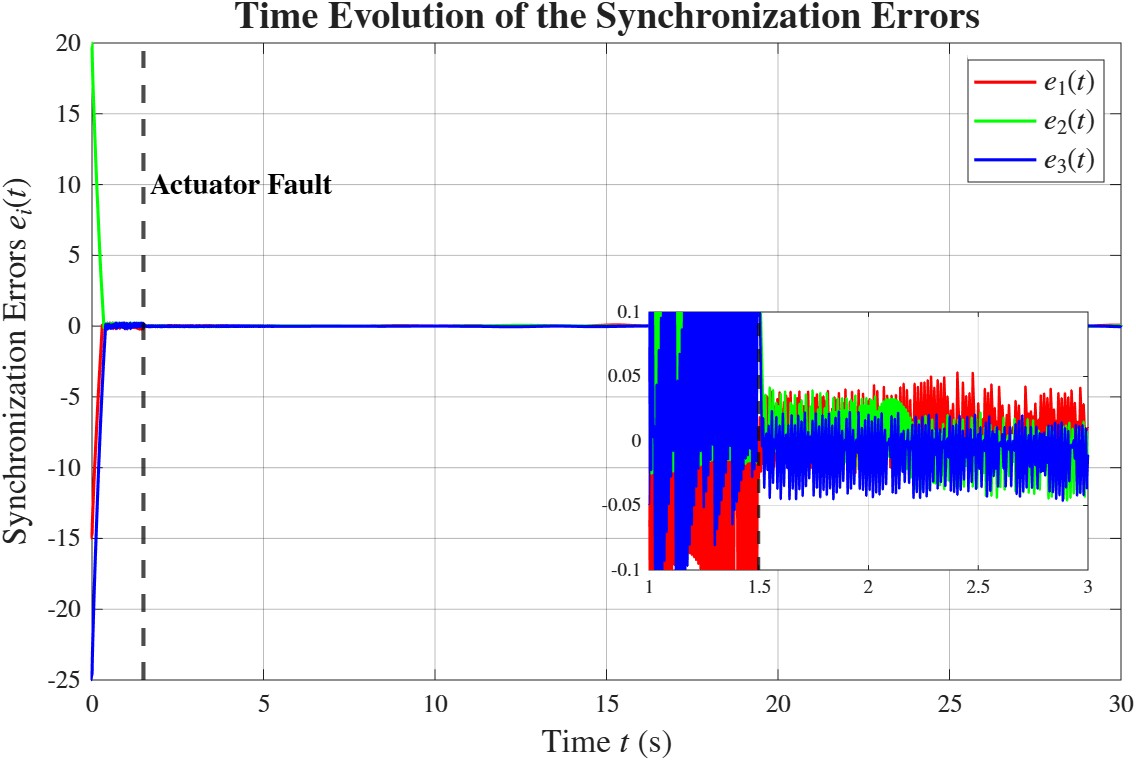}
\caption{Time evolution of the synchronization errors $e_i(t)$ with an inset showing a magnified view around the time of the actuator fault injection.}
\label{fig:time_evol}
\end{figure}

To provide a detailed view of the transient performance, the time evolution of the individual synchronization error components $e_i(t)$ is depicted in Figure~\ref{fig:time_evol}. The large initial scale clearly illustrates the remote starting conditions of the slave system. Despite this massive initial deviation, the errors rapidly converge toward the origin. More importantly, the embedded inset figure reveals the precise behavior of the system during the critical phase of the severe actuator fault injection at $t=1.5$\,s. The magnified view confirms that while a minute perturbation occurs, the adaptive learning mechanism instantly counteracts the failure, tightly bounding the residual errors within a negligible neighborhood of zero without any divergent behavior.

\begin{figure}[H]
\centering
\includegraphics[width=0.9\linewidth]{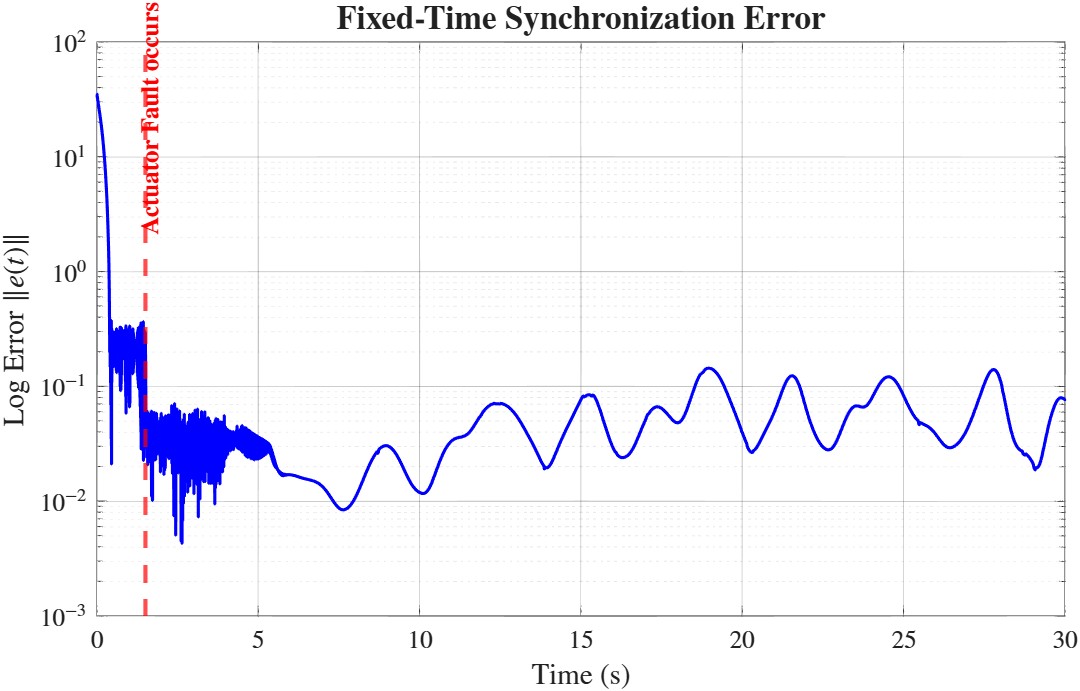}
\caption{Logarithmic evolution of the synchronization error norm $\|e(t)\|$.}
\label{fig:fixed_time_proof}
\end{figure}

The time evolution of the overall synchronization error norm $\|e(t)\|$ (in logarithmic scale) is presented in Fig.~\ref{fig:fixed_time_proof}. The error decreases sharply and strictly converges well before the theoretical upper bound $T_{\max}$, completely confirming the practical fixed-time stability derived in Theorem~\ref{thm:stability}. The robust adaptive mechanism (specifically the RBFNN and the bound estimator $\hat{\delta}$) reacts instantaneously to the fault, suppressing the perturbation and keeping the error tightly bounded within a small residual set $\Delta_{res}$ (strictly below $10^{-1}$), rigorously avoiding any singularity issues.

\begin{figure}[H]
\centering
\includegraphics[width=0.9\linewidth]{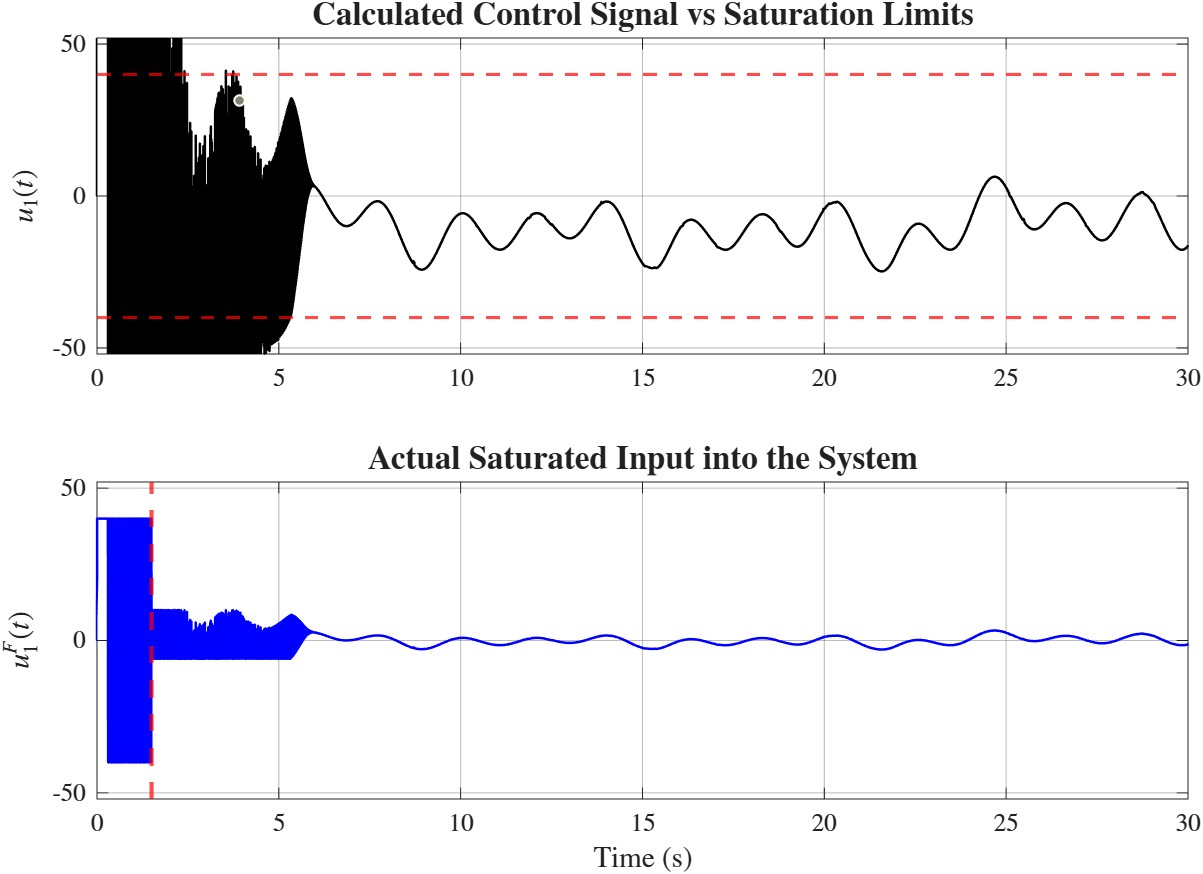}
\caption{Control input signals for the first component. Top: computed control $u_1(t)$; Bottom: actual saturated input $u^F_1(t)$.}
\label{fig:inputs}
\end{figure}

Figure~\ref{fig:inputs} illustrates the dynamic behavior of the control signals. The top plot shows the ideal computed control effort $u_1(t)$ operating within the hard saturation limits ($u_{\max} = \pm 40$), effectively smoothed by the boundary layer technique to eliminate physical chattering. The bottom plot displays the actual saturated input $u^F_1(t)$ effectively applied to the plant. The physical impact of the actuator fault at $t=1.5$ s is clearly visible through the sudden $80\%$ reduction in control amplitude. The controller successfully dynamically reconfigures the input energy to compensate for this physical degradation without violating the saturation constraints.

\begin{figure}[H]
\centering
\includegraphics[width=0.9\linewidth]{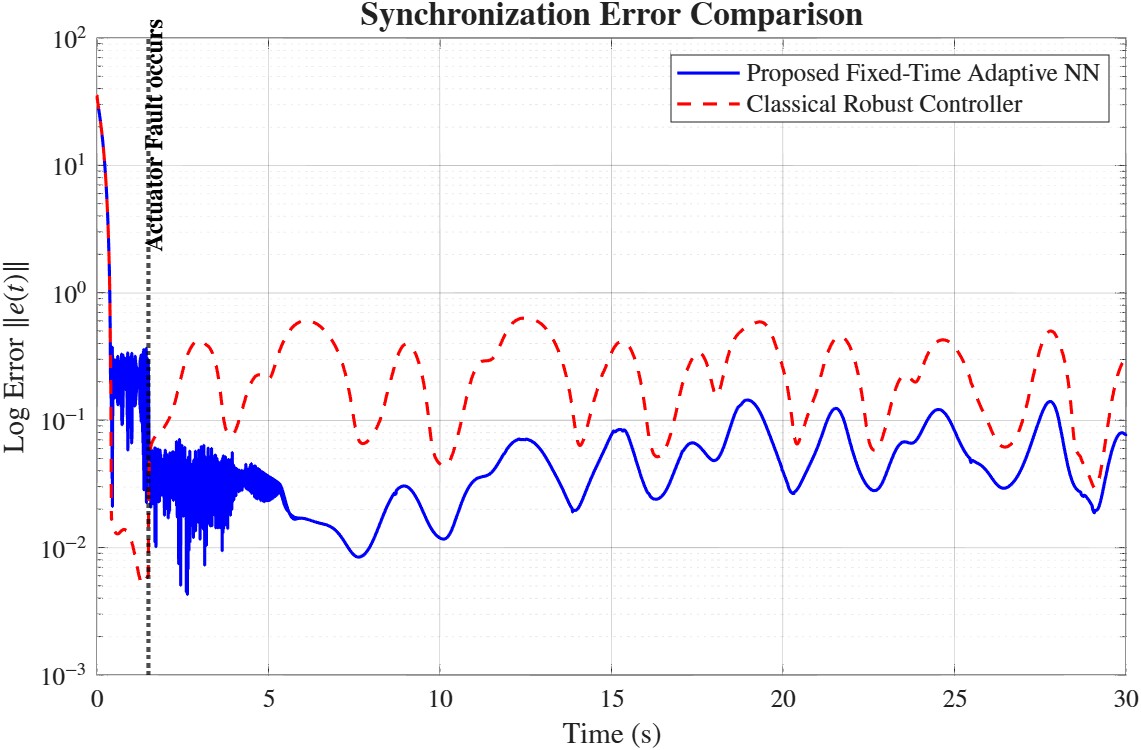}
\caption{Comparison of synchronization errors: proposed controller (solid blue) vs. classical robust controller (dashed red).}
\label{fig:comparison}
\end{figure}

% --- BLOC 1 : COMPARAISON VS CLASSICAL ROBUST (IAE, ISE, RMSE) ---
Finally, a comparative simulation with a classical robust controller (under identical initial conditions and fault occurrences) highlights the superiority of the proposed approach. As shown in Fig.~\ref{fig:comparison}, while the classical controller manages the initial tracking, it suffers significant performance degradation and unacceptable steady-state oscillations after the fault. In contrast, by leveraging the non-linear fractional leakage terms and the RBFNN, the proposed fixed-time adaptive neural controller maintains strict tracking precision and robust fault tolerance.

To provide a rigorous quantitative evaluation and isolate the impact of the nonlinear fractional leakage terms, a comparative and ablation study is conducted over $t \in [0, 30]$\,s under identical initial conditions, actuator fault severity ($\underline{\rho} = 0.2$), and symmetric saturation constraints ($u_{\max} = 40$). Three schemes are evaluated: (i) the classical robust baseline without neural approximation, (ii) an ablation variant without nonlinear leakage ($\sigma_2 = \sigma_4 = 0$), and (iii) the proposed full adaptive RBFNN controller ($\sigma_1 = \sigma_3 = 0.1$, $\sigma_2 = \sigma_4 = 0.05$). The empirical settling time $T_s$ (with tolerance $0.1$), steady-state residual error norms (Max / RMSE), total control energy $E_u = \int_0^T \|\operatorname{sat}(u(t))\|_2^2\,dt$, and saturation activity are reported in Table~\ref{tab:performance_metrics}.

\begin{table}[htbp]
\centering
\caption{Quantitative performance comparison and ablation study under actuator faults ($\underline{\rho} = 0.2$) and input saturation ($u_{\max} = 40$).}
\label{tab:performance_metrics} 
\resizebox{\linewidth}{!}{%
\begin{tabular}{lccc}
\hline \hline
\textbf{Performance Metric} & \textbf{Classical Robust Baseline} & \textbf{Ablation ($\sigma_2 = \sigma_4 = 0$)} & \textbf{Proposed RBFNN (Full)} \\
\hline
\textbf{Settling Time} $T_s$ (s, tol $= 0.1$) & $> T_{\mathrm{end}}$ (N/A) & $1.51$ & $1.51$ \\
\textbf{Residual Error} (Max / RMSE) & $0.3675$ / $0.2103$ & $0.0956$ / $0.0296$ & $0.1440$ / $0.0574$ \\
\textbf{Control Energy} $E_u$ ($\int_0^T \|\operatorname{sat}(u(t))\|_2^2\,dt$) & $1870.49$ & $8646.28$ & $7724.96$ \\
\textbf{Saturation Activity} ($\%$) & $1.28\%$ & $39.96\%$ & $15.73\%$ \\
\hline \hline
\end{tabular}%
}
\end{table}

As summarized in Table~\ref{tab:performance_metrics}, the proposed full controller achieves rapid convergence ($T_s = 1.51\,\mathrm{s}$) and reduces the steady-state RMSE by $72.7\%$ ($0.0574$ vs. $0.2103$) compared with the classical robust baseline, which fails to enter the prescribed tolerance band within the simulation horizon. Furthermore, the ablation study confirms the anti-windup role of the nonlinear fractional leakage terms: removing $\sigma_2$ and $\sigma_4$ triggers parameter drift that more than doubles actuator saturation activity ($39.96\%$ vs. $15.73\%$) and increases control energy consumption by $11.9\%$ ($8646.28$ vs. $7724.96$).

% --- BLOC 2 : MÉTRIQUES DE SATURATION & ROBUSTESSE MONTE CARLO ---

\subsection{Quantitative Performance Indices and Statistical Robustness Analysis}
Beyond the baseline comparison in Table~\ref{tab:performance_metrics}, Table~\ref{tab:quant_metrics} reports additional error norms ($L_2$, RMSE, and $L_\infty$), post-fault residual set radius for $t \ge 10\text{ s}$, cumulative control energy $\int_0^T \|u(t)\|_2^2\,dt$, and peak actuator effort under strict saturation ($u_{\max} = 15$) and an abrupt 80\% actuator efficiency loss at $t = 1.5\text{ s}$. In the nominal execution of this stricter saturation test, the proposed Riemann--Liouville fixed-time adaptive controller achieves an $L_2$ error norm of $15.2412$ ($\text{RMSE} = 2.8011$), an $L_\infty$ peak error of $35.3553$, a post-fault maximum residual radius of $1.8417$ (with a steady-state mean of $0.7072$), and a cumulative control energy of $1113.47$, while strictly respecting the peak control bound of $15.0000$ across a $44.20\%$ saturation duty cycle.

To verify statistical robustness against variations in initial conditions and fractional order $\alpha$, a multi-trial Monte Carlo sweep ($N_{\text{trials}} = 20$) was performed under the same fault and saturation setup. Across all twenty runs, the controller maintains consistent convergence with a mean $L_2$ error of $15.5343 \pm 1.8740$, a mean RMSE of $2.8546 \pm 0.3426$, a mean peak error of $35.6190 \pm 2.8725$, and a bounded post-fault residual radius of $2.2287 \pm 0.2871$. Moreover, the control energy remains tightly clustered around $1109.23 \pm 26.96$ with zero peak constraint violations ($15.0000 \pm 0.0000$), confirming reliable practical fixed-time stability and repeatable fault-tolerant performance across perturbed operating conditions.
\begin{table}[htbp]
\centering
\caption{Quantitative performance metrics and multi-trial Monte Carlo statistical summary ($N_{\text{trials}} = 20$) for the proposed RL fixed-time controller under input saturation ($u_{\max} = 15$) and 80\% actuator efficiency loss at $t = 1.5\text{ s}$.}
\label{tab:quant_metrics}
\begin{tabular}{lcc}
\hline
Metric & Nominal Run & Monte Carlo ($\text{Mean} \pm \text{SD}$, $N=20$) \\
\hline
$L_2$ Error Norm & 15.2412 & 15.5343 $\pm$ 1.8740 \\
RMSE & 2.8011 & 2.8546 $\pm$ 0.3426 \\
$L_\infty$ Peak Error & 35.3553 & 35.6190 $\pm$ 2.8725 \\
Residual Set Radius ($t \ge 10\text{ s}$) & 1.8417 & 2.2287 $\pm$ 0.2871 \\
Control Energy $\int_0^T \|\operatorname{sat}(u(t))\|_2^2\,dt$ & 1113.47 & 1109.23 $\pm$ 26.96 \\
Peak Control Effort $\max_t \|\operatorname{sat}(u(t))\|_\infty$ & 15.0000 & 15.0000 $\pm$ 0.0000 \\
\hline
\end{tabular}
\end{table}

\newpage
\subsection{Comparative Analysis: Riemann--Liouville vs. Standard Caputo Adaptive Baseline}
\begin{figure}[H]
    \centering
    \includegraphics[width=0.85\textwidth]{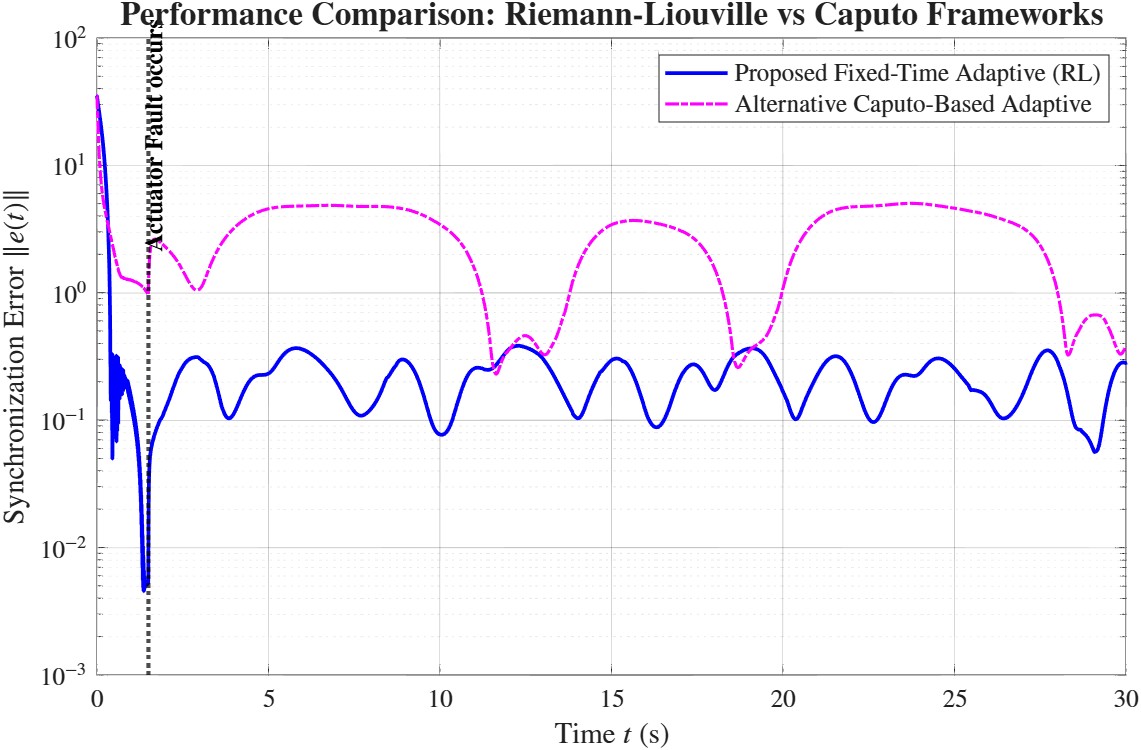}
    \caption{Performance comparison of the synchronization error norm $\|e(t)\|$ between the proposed Riemann--Liouville (RL) adaptive fixed-time controller (solid blue curve) and a standard Caputo-based adaptive baseline (dashed-dotted magenta curve) under an abrupt $80\%$ actuator efficiency loss at $t = 1.5\text{ s}$ (marked by the vertical dotted line) and input saturation ($u_{\max} = 40$).}
    \label{fig:RL_vs_Caputo}
\end{figure}

To evaluate the closed-loop performance of the proposed Riemann--Liouville (RL) adaptive fixed-time controller against a conventional Caputo-based adaptive scheme from the literature, a dedicated comparative simulation was performed. As depicted in Fig.~\ref{fig:RL_vs_Caputo}, both controllers are subjected to identical operating conditions, including input saturation ($u_{\max} = 40$) and an abrupt $80\%$ actuator efficiency loss occurring at $t = 1.5\text{ s}$.

The simulation results clearly highlight the performance gap between the two schemes. The proposed RL-based adaptive fixed-time controller with dual linear and nonlinear fractional-power leakage (solid blue curve) achieves rapid convergence and maintains a tightly bounded residual synchronization error ($\|e(t)\|$ remaining well below $3 \times 10^{-1}$) throughout the entire simulation window, even after the actuator fault occurs. In contrast, the standard Caputo-based adaptive baseline (dashed-dotted magenta curve) exhibits higher transient peaks, slower convergence, and pronounced steady-state oscillations ranging between $10^0$ and $5 \times 10^0$. Thus, while the Caputo operator admits a simpler theoretical residual derivation when paired with the same fixed-time leakage structure, the proposed RL adaptive fixed-time design decisively outperforms standard Caputo-based adaptive schemes in terms of transient speed, tracking accuracy, and fault tolerance.

\subsection{Evaluation of the Saturation-Handling and Anti-Windup Strategy}
\begin{figure}[H]
    \centering
    \includegraphics[width=0.85\textwidth]{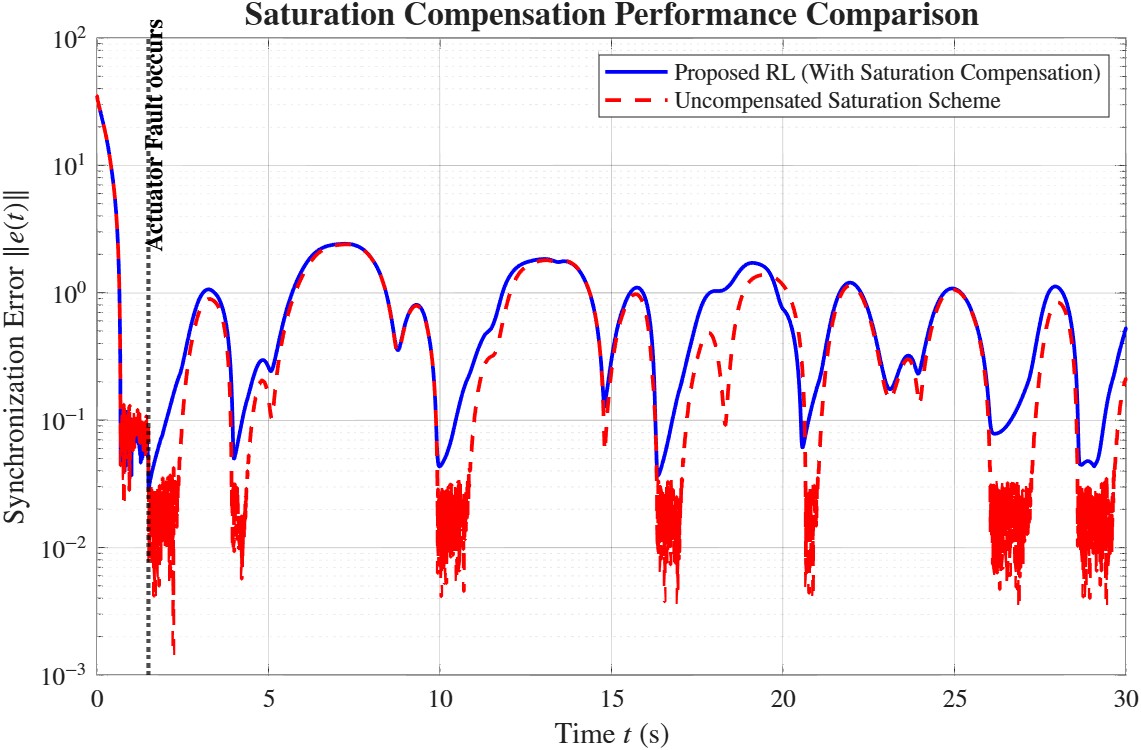}
    \caption{Time evolution of the synchronization error norm $\|e(t)\|$ comparing the proposed Riemann--Liouville adaptive fixed-time controller with adaptive saturation-bound compensation and nonlinear anti-windup leakage (solid blue curve) against the uncompensated scheme (dashed red curve) under severe input constraints ($u_{\max} = 15$) and an $80\%$ actuator efficiency loss at $t = 1.5\text{ s}$.}
    \label{fig:Benchmark_NoClass}
\end{figure}

To rigorously validate the effectiveness of the proposed saturation-handling and anti-windup mechanism, a comparative evaluation was conducted under strict input constraints ($u_{\max} = 15$) and an abrupt $80\%$ actuator efficiency loss occurring at $t = 1.5\text{ s}$ (marked by the vertical dotted line). As illustrated in Fig.~\ref{fig:Benchmark_NoClass}, the comparative analysis involves two configurations: the proposed Riemann--Liouville (RL) adaptive fixed-time scheme incorporating adaptive uncertainty-bound estimation ($\hat{\delta}$) and nonlinear anti-windup leakage ($\sigma_2, \sigma_4$) (solid blue curve), and an uncompensated synchronization scheme without these saturation-handling mechanisms (dashed red curve).

The simulation results clearly reveal the performance limitations of omitting these mechanisms. The uncompensated scheme (dashed red curve) suffers from severe high-frequency chattering and transient fluctuations whenever the control signals hit the strict input bounds, due to adaptation windup triggered by unmodeled saturation deficits. In contrast, by absorbing the bounded saturation discrepancy into the adaptive bound $\hat{\delta}$ and suppressing parameter drift via the nonlinear fractional-power leakage terms ($\sigma_2, \sigma_4$), the proposed RL-based scheme (solid blue curve) successfully circumvents windup issues, ensuring smooth transient recovery and robust practical fixed-time stability despite aggressive input limits and actuator degradation.
\subsection{Parametric Sensitivity Analysis}
\label{subsec:sensitivity}
To systematically evaluate the robustness of the proposed framework, three key architectural and physical parameters were investigated:

\subsubsection{Resilience to Severe Actuator Efficiency Losses}  
\begin{figure}[H]
    \centering
    \includegraphics[width=0.85\textwidth]{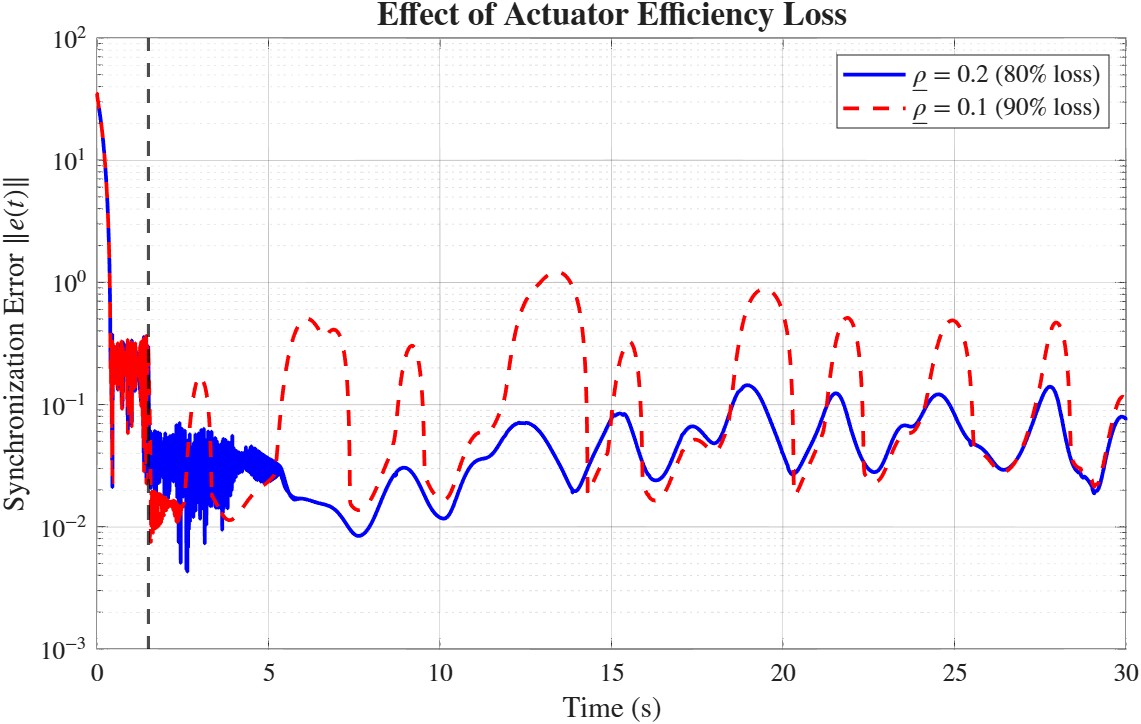}
    \caption{Time evolution of the synchronization error norm $\|e(t)\|$ comparing an 80\% actuator efficiency loss ($\underline{\rho} = 0.2$, solid blue curve) and a severe 90\% loss ($\underline{\rho} = 0.1$, dashed red curve) occurring at $t = 1.5\text{ s}$ (marked by the vertical dashed line). The results demonstrate that while a more severe degradation slightly enlarges the residual set and increases steady-state fluctuations, practical fixed-time stability and convergence are successfully preserved.}
    \label{fig:actuator_efficiency_effect}
\end{figure}

    The fault-tolerant mechanism was rigorously tested under substantial actuator degradation. As illustrated in Fig.~\ref{fig:actuator_efficiency_effect}, the proposed controller maintains practical fixed-time synchronization under a 80\% efficiency loss ($\underline{\rho} = 0.2$) and remains stable even under an extreme 90\% degradation ($\underline{\rho} = 0.1$). While a more severe fault level moderately enlarges the residual set and slows down the transient response, the closed-loop trajectories consistently converge to a compact neighborhood of zero, confirming that the scheme can handle severe actuator faults without loss of stability.
    
Furthermore, throughout these fault scenarios, the adaptive estimates $\|\hat{W}(t)\|_F$ and $|\hat{\delta}(t)|$ exhibit a brief transient peak during the initial synchronization phase ($\|\hat{W}(t)\|_F \le 167.72$ and $|\hat{\delta}(t)| \le 262.21$ prior to the fault), after which the linear and nonlinear leakage terms damp the parameters into compact steady-state neighborhoods. In the post-fault steady-state regime ($t \ge 10\text{ s}$), as the actuator efficiency drops by half from $\underline{\rho} = 0.2$ to $\underline{\rho} = 0.1$, the adaptive estimates scale in close agreement with the theoretical bounds $\rho^{-1}W^*$ and $\delta^*/\underline{\rho}$: the post-fault mean of $\|\hat{W}(t)\|_F$ increases from $10.2916$ (final value $6.6491$) to $26.3659$ (final value $15.2626$), while the post-fault mean of $|\hat{\delta}(t)|$ increases from $18.7173$ (final value $14.2833$) to $44.7142$ (final value $28.2153$).

\subsubsection{Sensitivity to Fractional Order $\alpha$}
\begin{figure}[H]
\centering
\includegraphics[width=0.9\linewidth]{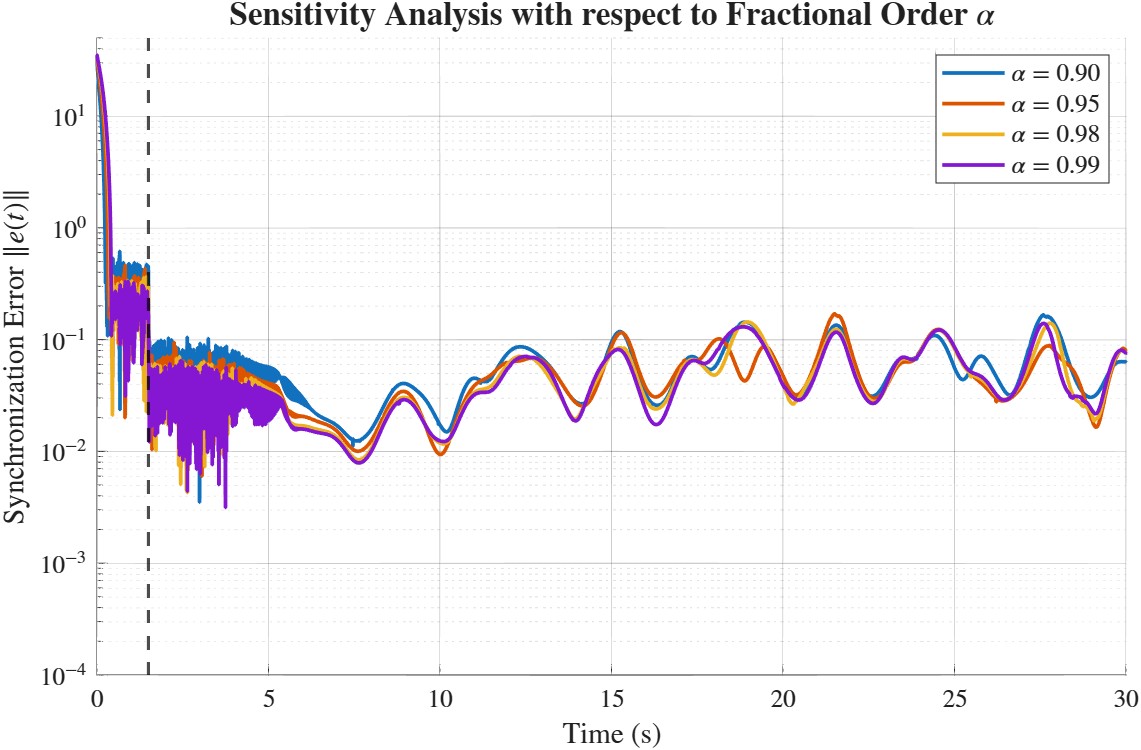}
\caption{Sensitivity to Fractional Order $\alpha$.}
\label{fig:alpha_sensitivity}
\end{figure}

To further evaluate the robustness of the proposed framework, a sensitivity analysis with respect to the fractional order $\alpha$ was conducted over the range $\alpha \in [0.90, 0.99]$. As illustrated in Fig.~\ref {fig:alpha_sensitivity}, all tested orders successfully achieve rapid practical fixed-time synchronization within the initial transient phase ($\approx 2\text{ s}$). The corresponding root mean square error (RMSE) values—ranging from $1.3358$ for $\alpha = 0.90$ to $2.1249$ for $\alpha = 0.99$—demonstrate that while smaller fractional orders introduce stronger hereditary properties that assist in smoothing steady-state fluctuations, the closed-loop system maintains consistent performance and robust stability across the entire spectrum.

\subsubsection{Impact of Leakage Parameters ($\sigma_i, \kappa_i$)}
\begin{figure}[H]
\centering
\includegraphics[width=0.9\linewidth]{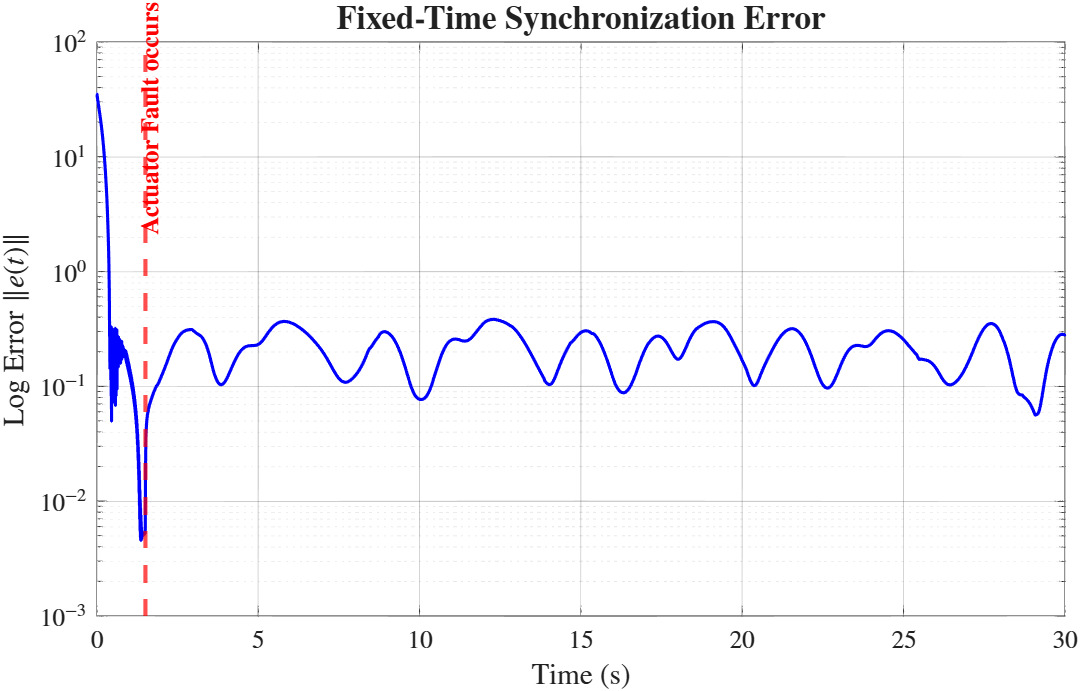}
\caption{Time evolution of the logarithmic synchronization error $\|e(t)\|$ under an 80\% actuator efficiency loss occurring at $t = 1.5\text{ s}$ (indicated by the dashed red line), obtained with the adjusted leakage parameters ($\sigma_1 = \sigma_3 = 1.0$, $\sigma_2 = \sigma_4 = 0.8$). These parameters successfully balance the theoretical settling-time bound ($T_{\max} \le 69.2\text{ s}$) and the practical UUB convergence performance.}
\label{fig:leakage_impact}
\end{figure}

Fig.~\ref{fig:leakage_impact} illustrates the inherent trade-off associated with the leakage coefficients. When larger leakage parameters are selected ($\sigma_1=\sigma_3=1.0$, $\kappa_1=\kappa_2=\sigma_2=\sigma_4=0.8$), the analytical settling-time bound becomes tighter ($T_{\max} \le 69.2$\,s). However, the steady-state residual set is noticeably larger. Conversely, smaller leakage coefficients ($\sigma_1=\sigma_3=0.1$, $\kappa_1=\kappa_2=\sigma_2=\sigma_4=0.01$) significantly reduce the residual error and improve the steady-state accuracy, at the price of a more conservative theoretical bound $T_{\max}$. This confirms the classical compromise between the tightness of the settling-time estimate and the size of the residual set in practical fixed-time adaptive designs.

\subsubsection{Effect of RBFNN Size ($N$)}
\begin{figure}[htbp]
    \centering
    \includegraphics[width=0.85\textwidth]{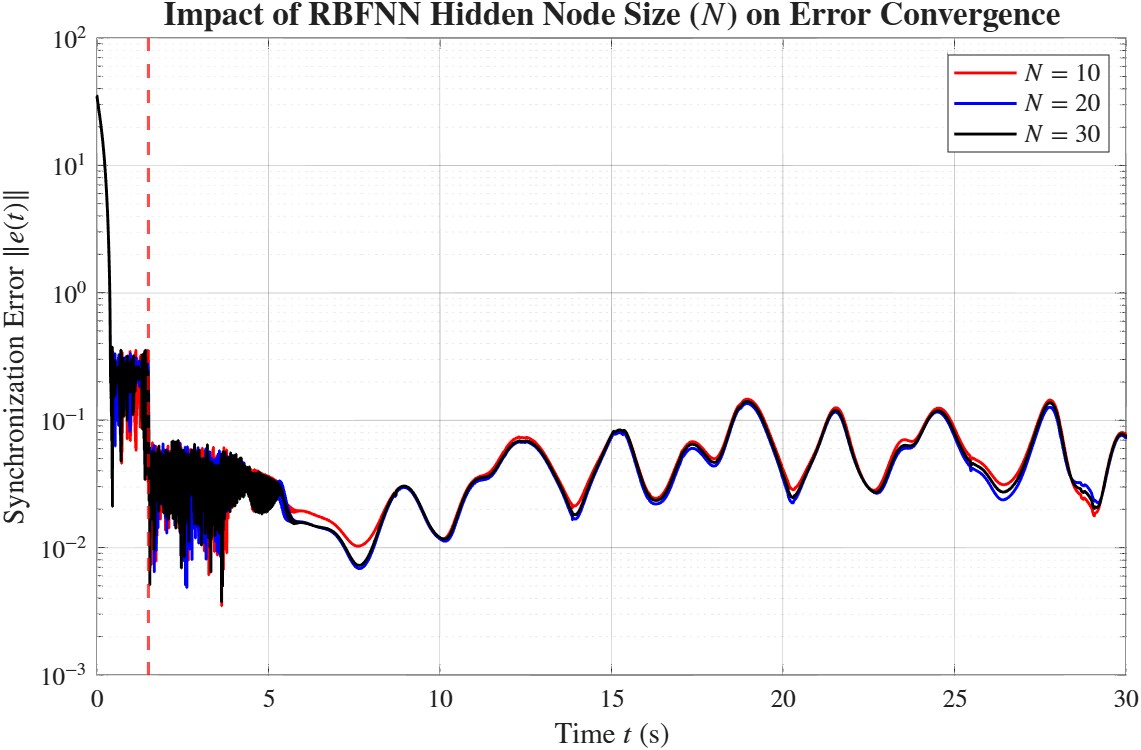}
    \caption{Time evolution of the synchronization error norm $\|e(t)\|$ for different RBFNN hidden node sizes ($N \in \{10, 20, 30\}$) under an 80\% actuator efficiency loss at $t = 1.5\text{ s}$. As demonstrated, increasing $N$ enhances approximation capability for unknown memristive dynamics, thereby reducing steady-state residual oscillations.}
    \label{fig:nn_size}
\end{figure}

The influence of the number of hidden nodes is examined for $N \in \{10, 20, 30\}$ (see Fig.~\ref{fig:nn_size}). The synchronization errors obtained with the three network sizes are very close. A slight reduction of the residual oscillations is observed when increasing $N$ from 10 to 20, while further increasing the network size to $N=30$ brings only marginal improvement. These results indicate that $N=20$ already offers a satisfactory balance between approximation capability and computational complexity.
\\

From an implementation standpoint, both the memristive network dynamics and the adaptive RBFNN update laws rely extensively on matrix operations, particularly matrix multiplication. It is worth noting that numerous fast algorithms exist for matrix multiplication, and that several other matrix operations can likewise be reformulated solely in terms of matrix multiplication. In higher-dimensional settings, modern and practically implementable accelerated matrix multiplication schemes—such as the corrected formulation presented in~\cite{respondek2025correction}—can be employed to reduce computational overhead.

\section{Conclusion}
\label{sec:conclusion}
This paper has addressed the practical fixed-time synchronization problem for uncertain Riemann--Liouville fractional-order systems subject to severe actuator faults and input saturation constraints. An adaptive neural control scheme was developed to ensure that the synchronization error converges to a compact residual neighborhood of the origin within an explicit, initialization-independent upper bound $T_{\max}$.

By constructing a positive-definite Lyapunov candidate function tailored to the Riemann--Liouville operator, it was established that the Radial Basis Function Neural Network (RBFNN) approximates the unknown nonlinear dynamics while the adaptive update laws, incorporating linear and fractional-power nonlinear leakage terms, prevent neural weight drift (parameter windup). This structure accommodates actuator efficiency losses, bias faults, and bounded saturation discrepancies, guaranteeing that all closed-loop signals, including the adaptive estimates, remain Uniformly Ultimately Bounded (UUB).

Numerical simulations on chaotic fractional-order memristive neural networks (FOMNNs) confirmed the effectiveness of the proposed framework compared with classical robust and standard Caputo adaptive baselines. Quantitative evaluations—including Integral of Absolute Error (IAE), $L_2$/$L_\infty$ norms, RMSE, and Monte Carlo robustness trials under up to 80\% and 90\% actuator efficiency losses and input saturation—demonstrated consistent tracking accuracy and smooth control execution despite actuator degradation and discontinuous memristive switching.

Future research will aim to extend this fault-tolerant practical fixed-time architecture to fractional multi-agent networks and to investigate the explicit impact of combined state and control input time-varying delays on the theoretical settling-time bounds.
\section*{Declarations}

\noindent\textbf{Funding:} The authors received no specific funding for this work. \\

\noindent\textbf{Conflict of Interest:} The authors declare that they have no known competing financial interests or personal relationships that could have appeared to influence the work reported in this paper. \\

\noindent\textbf{Data Availability:} The MATLAB simulation scripts that support the findings of this study are available from the corresponding author upon reasonable request.\\ 
\noindent\textbf{AI Tools:} During the preparation of this work, the authors used Google Gemini in order to improve the English language quality, refine sentence structure, and assist with LaTeX formatting. After using this tool, the authors thoroughly reviewed and edited the manuscript, and take full responsibility for the final content of the publication.
\newpage
\appendix
\section{Summary of Notations}
\label{app:notation}
For ease of reference, the principal mathematical symbols, fractional operators, and control parameters used throughout this paper are summarized in Table~\ref{tab:notation}.
\begin{table}[htbp]
\centering
\caption{Summary of Key Mathematical Symbols and Parameters}
\label{tab:notation}
\renewcommand{\arraystretch}{1.1}
\setlength{\arrayrulewidth}{0.4pt}
\begin{tabular}{@{}lp{9.8cm}@{}}
\hline
\textbf{Symbol} & \textbf{Description} \\
\hline
\multicolumn{2}{@{}l}{\textit{\underline{Fractional Calculus \& States}}} \\
$\alpha \in (0,1)$ & Fractional order of the RL derivative \\
${}_{0}^{\mathrm{RL}}D_t^\alpha,\, {}_{t_0}^{\mathrm{RL}}I_t^\alpha$ & RL fractional derivative and integral operators \\
$y(t),\, x(t) \in \mathbb{R}^n$ & Master and slave state vectors \\
$e(t) \in \mathbb{R}^n$ & Tracking error ($e = x - y$) \\
\hline
\multicolumn{2}{@{}l}{\textit{\underline{Faults \& Saturation}}} \\
$u(t),\, \operatorname{sat}(u(t)) \in \mathbb{R}^n$ & Nominal and saturated control inputs \\
$\Delta u(t),\, u_{\max}$ & Saturation gap ($\operatorname{sat}(u)-u$) and bound \\
$\rho,\, \underline{\rho},\, \bar{\rho}$ & Fault efficiency matrix ($\operatorname{diag}(\rho_i)$) and bounds ($0<\underline{\rho}\le\rho_i\le\bar{\rho}\le 1$) \\
\hline
\multicolumn{2}{@{}l}{\textit{\underline{RBFNN \& Uncertainties}}} \\
$\Psi(Z),\, N$ & RBF vector ($\mathbb{R}^N$) and node count \\
$W^*,\, \hat{W}(t),\, \tilde{W}(t)$ & Ideal weight matrix ($\mathbb{R}^{N\times n}$), estimate, and error ($W^*-\hat{W}$) \\
$\mathcal{D}(t),\, \delta^*$ & Lumped uncertainty ($\varepsilon(Z)+D_{\mathrm{total}}(t)$) and bound \\
$\hat{\delta}(t),\, \tilde{\delta}(t)$ & Adaptive bound estimate and error ($\frac{\delta^*}{\underline{\rho}}-\hat{\delta}$) \\
\hline
\multicolumn{2}{@{}l}{\textit{\underline{Gains, Leakage \& Stability}}} \\
$k_1,\, k_2 > 0$ & Stabilizing gains ($\operatorname{sig}(e)^{\gamma_1}$, $\operatorname{sig}(e)^{\gamma_2}$, $0<\gamma_1<1<\gamma_2$) \\
$\Gamma = \Gamma^\top > 0,\, \eta > 0$ & Adaptation gain matrix and scalar gain \\
$\sigma_1,\sigma_3 > 0;\, \sigma_2,\sigma_4 > 0$ & Linear and higher-order fractional leakage gains \\
$V(t) = x_1 + x_2 + x_3$ & Lyapunov function with scalar terms $x_i$ \\
$p,\, q,\, c_1,\, c_2,\, c_W$ & Exponents ($p=\frac{\gamma_1+1}{2}$, $q=\frac{\gamma_2+1}{2}$) and norm constants \\
$A,\, B,\, \Delta_{\mathrm{res}},\, T_{\max}$ & Damping gains, residual bound, and settling-time bound \\
\hline
\end{tabular}
\end{table}
\newpage
\bibliographystyle{elsarticle-num}

\end{document}